\documentclass[11pt,a4paper]{article}
\usepackage[margin=25mm,headheight=14pt]{geometry}
\usepackage[T1]{fontenc}
\usepackage{amsmath,amssymb,amsthm,mathtools}
\usepackage{newtxtext,newtxmath}
\usepackage{enumitem,microtype}
\usepackage{array,booktabs}
\usepackage[noadjust,nocompress]{cite}
\usepackage{indentfirst}
\usepackage{xcolor}
\usepackage[hypertexnames=false]{hyperref}
\definecolor{linkblue}{HTML}{254C68}
\usepackage[capitalize,nameinlink,sort]{cleveref}
\crefname{equation}{}{}

\DeclareMathAlphabet{\mathsfit}{OT1}{\sfdefault}{m}{it}
\SetMathAlphabet{\mathsfit}{bold}{OT1}{\sfdefault}{b}{it}

\newtheorem{theorem}{Theorem}[section]

\crefname{maintheorem}{Theorem}{Theorems}
\newtheorem{lemma}[theorem]{Lemma}
\newtheorem{proposition}[theorem]{Proposition}

\theoremstyle{definition}
\newtheorem{definition}[theorem]{Definition}
\theoremstyle{remark}

\numberwithin{equation}{section}

\providecommand{\C}{\mathbb{C}}
\providecommand{\Z}{\mathbb{Z}}

\DeclareMathOperator{\im}{im}

\providecommand{\Span}{\operatorname{span}}
\NewDocumentCommand{\llrr}{O{1}O{n}}{\left\lBrack #1,#2\right\rBrack}
\DeclareMathOperator{\Der}{Der}

\setlist{topsep=5pt,itemsep=3pt,parsep=0pt,leftmargin=2em,listparindent=2em}
\allowdisplaybreaks[4]

\newcommand{\An}{A_n}
\newcommand{\Wn}{W_n}
\newcommand{\Sn}{S_n}
\newcommand{\Sbar}{\overline S_n}
\newcommand{\Kn}{K_n}
\newcommand{\gl}{\mathfrak{gl}}
\newcommand{\sln}{\mathfrak{sl}_n}
\newcommand{\h}{\mathfrak h}
\DeclareMathOperator{\diver}{div}
\DeclareMathOperator{\Supp}{Supp}
\DeclareMathOperator{\Ann}{Ann}
\DeclareMathOperator{\tr}{tr}
\DeclareMathOperator{\Ind}{Ind}
\hypersetup{colorlinks=true,linkcolor=linkblue,citecolor=linkblue,urlcolor=linkblue,
  pdftitle={Classification of simple Harish-Chandra modules over the Lie algebra of polynomial vector fields with constant divergence},
  pdfsubject={Classification with the constant-divergence transfer lemma and the rank-two differentiator lemma},pdfauthor={}}

\usepackage{etoolbox}
\BeforeBeginEnvironment{thebibliography}{\phantomsection\addcontentsline{toc}{section}{References}}
\apptocmd{\thebibliography}{\setlength{\itemsep}{2pt}}{}{}

\title{\bfseries Classification of simple Harish--Chandra modules
over the Lie algebra of polynomial vector fields
on $\C^n$ with constant divergence}
\author{Jinxin Hu$^1$ and Rencai L\"u$^2$}
\date{}
\begin{document}
\footnotetext[1]{J. Hu, Department of Mathematics, Soochow University, Suzhou 215506, China,
{\em E-mail address }: \url{20244007004@stu.suda.edu.cn}}
\footnotetext[2]{R. L\"u, Department of Mathematics, Soochow University, Suzhou 215506, China,
{\em E-mail address }: \url{rlu@suda.edu.cn}}
\maketitle

\begin{abstract}
For each integer $n\geq2$, let $\Sbar$ be the Lie algebra
of polynomial vector fields on $\C^n$ with constant divergence. In this paper, we classify all simple Harish--Chandra $\Sbar$-modules.
Every such module is isomorphic to a simple
$\Sbar$-subquotient of a Shen--Larsson tensor module $F(P,M)$,
where $P$ is a simple weight module over the polynomial Weyl
algebra and $M$ is a simple Harish--Chandra module over
the general linear Lie algebra.
In particular, the results confirm our earlier conjecture
in \cite{HL2025}.
\end{abstract}

\medskip


\section{Introduction}
\label{sec:introduction}
Let $\C$, $\mathbb R$, $\mathbb Q$ and $\Z$ denote the sets of
complex numbers, real numbers, rational numbers and integers,
respectively.
For $n\geq2$, we denote by $A_n$ the polynomial algebra
$\C[t_1,\ldots,t_n]$ in $n$ variables.
The Lie algebra of polynomial vector fields on $\C^n$ is
$W_n=\Der_{\C}A_n$.
Let $S_n$ and $\Sbar$ be the subalgebras of $W_n$ consisting
of all vector fields with zero and constant divergence,
respectively. 
The Lie algebras $W_n$ and $\Sbar$ have a common Cartan
subalgebra $\h=\bigoplus_{i=1}^n\C t_i\partial_i$, where \(\partial_i=\partial/\partial t_i\).
A module over $W_n$ or $\Sbar$ is called a weight module
if it decomposes into a direct sum of $\h$-weight spaces.
A weight module is called a Harish--Chandra module if all
its weight spaces are finite-dimensional.
It is called bounded if the dimensions of its weight spaces
are uniformly bounded.

The Lie algebra of vector fields on the $n$-dimensional
algebraic torus is
$\Der_{\C}\C[t_1^{\pm1},\ldots,t_n^{\pm1}]$.
Billig and Futorny~\cite{BF2016} used the $A$-cover method
to classify all simple Harish--Chandra modules over this
Lie algebra.
The $A$-cover method has become an important tool in the
study of weight modules over Lie algebras of Cartan type.
Billig and Talboom~\cite{BT2018}
studied weight modules over the subalgebra of divergence-zero
vector fields.
The modules they considered have finite-dimensional weight
spaces and admit a compatible action of the Laurent polynomial
algebra.
They classified all simple and indecomposable modules in
this category.
Dubsky, Guo, Yao and Zhao~\cite{DGYZ2019} studied tensor
modules over this subalgebra.
They determined when these modules are simple and studied
their submodule structure.

For the Lie
algebras of polynomial vector fields on $\C^n$, Penkov and
Serganova~\cite{PS1999} described the supports of simple
weight modules over both $W_n$ and $\Sbar$.
Cavaness and Grantcharov~\cite{CG2017} classified the simple
bounded weight $W_2$-modules.
Using the $A$-cover method, Xue and L\"u~\cite{XL2023}
extended this classification to $W_n$ for arbitrary $n$.
Grantcharov and Serganova~\cite{GS2022} classified all simple
Harish--Chandra $W_n$-modules.
For $S_n$, we established simplicity and isomorphism criteria
for tensor modules and determined their simple subquotients
in the reducible cases~\cite{HL2026}.
In our previous work~\cite{HL2025}, we classified all simple
Harish--Chandra $\overline S_2$-modules.

Tensor modules play an important role in the above
classification results.
Shen~\cite{Shen1986} and Larsson~\cite{Larsson1992}
developed tensor representations of Lie algebras of vector
fields.
Let $K_n$ be the polynomial Weyl algebra and let $\gl_n$ be the general linear
Lie algebra of $n\times n$ complex matrices.
For a $K_n$-module $P$ and a $\gl_n$-module $V$,
Shen's homomorphism defines a $W_n$-module structure on
$P\otimes_{\C}V$.
The resulting module is called a Shen--Larsson tensor module
and is denoted by $F(P,V)$.
For simple $P$ and $V$, Liu, L\"u and Zhao~\cite{LLZ2018}
established simplicity criteria for $F(P,V)$ and described
its submodule structure in the reducible cases.
Grantcharov and Serganova~\cite{GS2022} showed that every
nontrivial simple Harish--Chandra $W_n$-module is isomorphic
to a tensor module or to the unique simple submodule of a
tensor module in the de Rham complex.
They also gave a necessary and sufficient condition for
$F(P,V)$ to have finite-dimensional weight spaces.

In this paper, based on the $A$-cover method developed by
Billig and Futorny~\cite{BF2016}, the support theorem of
Penkov and Serganova~\cite{PS1999}, the classification theorem of
Grantcharov and Serganova~\cite{GS2022}, and our previous
work~\cite{HL2025,HL2026}, we classify all simple Harish--Chandra
$\Sbar$-modules for arbitrary $n\geq2$.
We show that every such module is isomorphic to a simple
$\Sbar$-subquotient of a Shen--Larsson tensor module $F(P,V)$,
where $P$ is a simple weight $K_n$-module and $V$ is a simple
Harish--Chandra $\gl_n$-module.
Our classification proceeds in two parts.
In the first part, we classify the simple bounded weight
$\Sbar$-modules. This is achieved by finding an explicit $A_n$-cover of the adjoint $S_n$-module.
The adjoint $W_n$-module admits a natural compatible
$A_n$-module structure~\cite{XL2023}.
However, the adjoint $S_n$-module admits no compatible
$A_n$-module structure.
A similar observation was made for $S_2$ in
\cite{HL2025}.
In the second part, we classify the simple non-bounded
Harish--Chandra $\Sbar$-modules by means of parabolic induction.

The paper is organized as follows.
In \cref{sec:notation-and-basic-constructions}, we introduce
some notation and recall several preliminary results.
In \cref{sec:the-exterior-square-module}, we classify the
simple bounded weight $\Sbar$-modules
(see \cref{thm:bounded-families}).
In \cref{sec:parabolic-reduction}, we classify the simple
non-bounded Harish--Chandra $\Sbar$-modules
(see \cref{thm:unbounded-classification}).
Together, these two theorems give a complete classification
of simple Harish--Chandra $\Sbar$-modules.

\section{Notation and preliminary results}
\label{sec:notation-and-basic-constructions}

Unless otherwise specified, all vector spaces, algebras, and tensor
products are over $\C$.

For a Lie algebra $\mathfrak g$, we denote by $U(\mathfrak g)$
its universal enveloping algebra and by $Z(\mathfrak g)$
the center of $U(\mathfrak g)$.
Let $\mathfrak p$ be a Lie subalgebra of $\mathfrak g$.
For a $\mathfrak p$-module $M$, the induced $\mathfrak g$-module is
\[
  \Ind_{\mathfrak p}^{\mathfrak g}M
  =U(\mathfrak g)\otimes_{U(\mathfrak p)}M,
  \qquad X(u\otimes v)=Xu\otimes v
\]
for $X\in\mathfrak g$, $u\in U(\mathfrak g)$ and $v\in M$.

For a vector space $V$, we denote by $V^*$ its dual space
$\operatorname{Hom}_{\C}(V,\C)$.

\subsection{Algebras and weight modules}
\label{sec:the-algebras-and-weight-convention}

Fix \(n\geq 2\). Let \(\An=\C[t_1,\ldots,t_n]\), and write
\(\partial_i=\partial/\partial t_i\), \(d_i=t_i\partial_i\).
The polynomial Witt algebra is
\[
 \Wn=\operatorname{Der}_{\C}(\An)
     =\bigoplus_{i=1}^n\An\partial_i,
\]
with bracket
\[
 [f\partial_i,g\partial_j]
   =f\partial_i(g)\partial_j-g\partial_j(f)\partial_i
 \qquad(f,g\in\An).
\]
For $X=\sum_{i=1}^n f_i\partial_i\in\Wn$, put
$\diver X=\sum_{i=1}^n\partial_i(f_i)\in\An$.
Then
\begin{equation}\label{eq:divergence-bracket}
  \diver[X,Y]=X(\diver Y)-Y(\diver X)
  \qquad(X,Y\in\Wn).
\end{equation}
We denote by $\Sbar$ the subalgebra of vector fields
of constant divergence.
It follows from \labelcref{eq:divergence-bracket} that
$\diver:\Sbar\to\C$ is a Lie algebra homomorphism.
Then $\Sn:=[\Sbar,\Sbar]$ is the subalgebra of vector fields
of divergence zero, which is an ideal of codimension one
in $\Sbar$.

Put
\[
 \h=\bigoplus_{i=1}^n \C d_i,
 \qquad
 \h_0=\h\cap\Sn
     =\operatorname{span}_{\C}\{d_i-d_{i+1}:1\leq i<n\}.
\]
Let \(\varepsilon_1,\ldots,\varepsilon_n\)
be the basis of \(\h^*\) dual to \(d_1,\ldots,d_n\). We identify
each \(\lambda\in\h^*\) with its coordinate vector
\((\lambda(d_1),\ldots,\lambda(d_n))\in\C^n\) in this basis.

The Weyl algebra \(\Kn\) is the unital associative algebra generated by
\(t_i,\partial_i\), \(1\leq i\leq n\), with defining relations
\[
 [t_i,t_j]=[\partial_i,\partial_j]=0,
 \qquad [\partial_i,t_j]=\delta_{i,j}.
\]

Let $\gl_n$ be the general linear Lie algebra consisting of all $n\times n$ matrices over $\C$.
For \(1\leq i,j\leq n\), let \(E_{i,j}\in\gl_n\) be the matrix with
\(1\) in position \((i,j)\) and zeros elsewhere. These matrix units
satisfy
\[
 [E_{i,j},E_{a,b}]
   =\delta_{j,a}E_{i,b}-\delta_{b,i}E_{a,j}
 \qquad(1\leq i,j,a,b\leq n).
\]
Write \(I_n=\sum_{i=1}^{n}E_{i,i}\) for the identity matrix.
We denote by $\sln$ the subalgebra of $\gl_n$ consisting of all traceless matrices.
The diagonal subalgebra of $\gl_n$ is 
\[
\mathfrak{h}_{\mathfrak{gl}}=\operatorname{span}\{E_{i,i}|1\leq i\leq n\}.\]
We regard $\gl_n$ as a Lie subalgebra of $\Wn$ via the embedding
\[
  E_{i,j}\longmapsto t_i\partial_j
  \qquad(1\leq i,j\leq n).
\]
In particular,
we identify $\mathfrak{h}_{\mathfrak{gl}}$ with $\mathfrak{h}$.

For $\mathcal L\in\{\Wn,\Sn,\Sbar,\Kn,\gl_n,\sln\}$, set
$\h_{\mathcal L}=\h_0$ if $\mathcal L\in\{\Sn,\sln\}$ and
$\h_{\mathcal L}=\h$ otherwise.
Let $V$ be a module over $\mathcal L$ or over a subalgebra of
$\mathcal L$ containing $\h_{\mathcal L}$.
We call $V$ a weight module if
\[
  V=\bigoplus_{\lambda\in\h_{\mathcal L}^*}V_\lambda,
  \qquad
  V_\lambda=\{v\in V:hv=\lambda(h)v
                    \text{ for all }h\in\h_{\mathcal L}\}.
\]
Its support is $\Supp V=\{\lambda\in\h_{\mathcal L}^*:V_\lambda\ne 0\}$,
and the multiplicity of a weight $\lambda$ is $\dim V_\lambda$.
A weight module with finite weight multiplicities is called a
Harish--Chandra module.
A weight module is called bounded if there exists
$r\in\mathbb{Z}_{\geq 0}$ such that all its weight multiplicities
are at most $r$.

For \(\mathfrak g\in\{\Wn,\Sn,\Sbar\}\), let $V$ be a $\mathfrak g$-module and an $A_n$-module.
We say $V$ is
an \(A\mathfrak g\)-module if
\begin{equation}\label{eq:compatible-actions}
 X\,f\,v = X(f)\,v + f\,X\,v
 \qquad (X\in\mathfrak g,\ f\in\An,\ v\in V).
\end{equation}
We say
$V$ is a weight \(A\mathfrak g\)-module if $V$ is a weight module over $\mathfrak g$.

For \(\alpha\in\Z_{\geq0}^n\), write
\[
 t^\alpha=\prod_{i=1}^n t_i^{\alpha_i},\qquad
 \partial^\alpha=\prod_{i=1}^n\partial_i^{\alpha_i},\qquad
 |\alpha|=\sum_{i=1}^n\alpha_i,\qquad
 \alpha!=\prod_{i=1}^n\alpha_i!.
\]

\subsection{Tensor modules}
\label{sec:tensor-modules-and-the-finite-multiplicity-condition}

From~\cite{Shen1986,LLZ2018}, we know that there exists an algebra homomorphism $\iota$
from $U(W_n)$ to \(\Kn\otimes U(\gl_n)\) given by
\begin{equation*}
 \iota:U(\Wn)\longrightarrow\Kn\otimes U(\gl_n),
 \qquad
 \iota(X)=X\otimes 1
   +\sum_{i=1}^{n}\sum_{j=1}^{n}\partial_i(f_j)\otimes E_{i,j},
\end{equation*}
where $X=\sum_{i=1}^nf_i\partial_i\in W_n$.

Let \(P\) be a \(\Kn\)-module and \(V\) a \(\gl_n\)-module.
The Shen--Larsson tensor $W_n$-module \(F(P,V)=P\otimes V\) is defined by $X w=\iota(X)w$ for all $X\in W_n$ and $w\in P\otimes V$.
Then for $X=\sum_{i=1}^nf_i\partial_i\in W_n$,
\begin{equation}\label{eq:tensor-action}
X (p\otimes v)= Xp\otimes v
   +\sum_{i=1}^{n}\sum_{j=1}^{n}
      \partial_i(f_j)\,p\otimes E_{i,j}v
 \qquad(p\in P,\ v\in V).
\end{equation}

For $f\in A_n$, $p\in P$, and $v\in V$, set
\[
 f (p\otimes v)=fp\otimes v.
\]
Together with the $W_n$-action, this makes $F(P,V)$ an $AW_n$-module.

By definition, we know that $\iota(U(S_n))\subseteq K_n\otimes U(\mathfrak{sl}_n)$.
Thus, for fixed $P$, the $\Sn$-module structure on $F(P,V)$
depends only on the underlying $\sln$-module structure of $V$.

Let $\C^n$ be the natural $\gl_n$-module with standard basis
$e_1,\ldots,e_n$. For $1\leq k\leq n$, its $k$th exterior power
$\Lambda^k\C^n$ has basis
\[
 e_{i_1}\wedge\cdots\wedge e_{i_k},
 \qquad 1\leq i_1<\cdots<i_k\leq n.
\]
The $\gl_n$-action on $\Lambda^k\C^n$ is given by
\[
 X(v_1\wedge\cdots\wedge v_k)
 =\sum_{r=1}^{k}
   v_1\wedge\cdots\wedge (Xv_r)\wedge\cdots\wedge v_k,
 \qquad X\in\gl_n,\quad v_1,\ldots,v_k\in\C^n.
\]
We take $\Lambda^0\C^n=\C$ with the trivial action.
For each $0\leq k\leq n$, the $\gl_n$-module $\Lambda^k\C^n$
is simple and remains simple upon restriction to $\sln$.

The following simplicity and isomorphism criteria for $\Wn$ and $\Sn$
are due, respectively, to
Liu--L\"u--Zhao~\cite[Theorem~3.1 and Lemma~3.7]{LLZ2018}
and Hu--L\"u~\cite[Theorem~3.1 and Proposition~3.1]{HL2026}.

\begin{proposition}\label{prop:simple-tensor-modules}
Let \(P,P'\) be simple \(\Kn\)-modules.
\begin{enumerate}[label=(\roman*),ref=(\roman*)]
\item\label{tensor:witt-simplicity}
Let $V$ and $V'$ be simple $\gl_n$-modules, neither of which is
isomorphic to any $\Lambda^k\C^n$,
$0\leq k\leq n$.
Then \(F(P,V)\) is simple over \(\Wn\), and
\[
 F(P,V)\cong F(P',V')\ \text{over }\Wn
 \quad\Longleftrightarrow\quad
 P\cong P'\ \text{over }\Kn
 \ \text{ and }\ V\cong V'\ \text{over }\gl_n.
\]
\item\label{tensor:zero-divergence-simplicity}
Let \(M,M'\) be simple \(\sln\)-modules,neither of which is
isomorphic to any $\Lambda^k\C^n$,
$0\leq k\leq n-1$.
Then \(F(P,M)\) is simple over \(\Sn\), and
\[
 F(P,M)\cong F(P',M')\ \text{over }\Sn
 \quad\Longleftrightarrow\quad
 P\cong P'\ \text{over }\Kn
 \ \text{ and }\ M\cong M'\ \text{over }\sln.
\]
\end{enumerate}
\end{proposition}

Put \(D=\frac1n\sum_{i=1}^n d_i\). Then $\Sbar=\Sn\rtimes\C D$.

For a \(\sln\)-module \(M\) and \(\chi\in\C\), let \(M^{(\chi)}\)
be the \(\gl_n\)-module extending \(M\) on which \(I_n\) acts as
\(n\chi\). Let \(\C_\chi\) denote the one-dimensional
\(\Sbar\)-module on which \(X\) acts as \(\chi\diver X\).
By definition, for every \(\Kn\)-module \(P\), we have
\[
 F(P,M^{(\chi)})\cong F(P,M^{(0)})\otimes\C_\chi
 \qquad\text{as \(\Sbar\)-modules}.
\]



\begin{lemma}\label{transfer:constant-divergence}
\begin{enumerate}[label=(\roman*),ref=(\roman*)]
\item\label{transfer:simplicity}
Let \(B\subseteq A\subseteq V\) be \(\Sbar\)-submodules of an
\(\Sbar\)-module \(V\). If \(A/B\) is simple over \(\Sn\), then
\(A/B\) and all its twists by \(\C_\chi\) are simple over \(\Sbar\).

\item\label{transfer:extensions}
Let \(V\) be a simple \(\Sn\)-module with representation
\(\sigma:\Sn\to\operatorname{End}_{\C}(V)\).
Assume that \(\sigma\) extends to \(\Sbar\), and fix one such extension
\(\rho_0:\Sbar\to\operatorname{End}_{\C}(V)\).
For each \(\chi\in\C\), the formula
\[
 \rho_\chi(X)=\rho_0(X)+\chi\,(\diver X)\operatorname{Id}_V
 \qquad (X\in\Sbar)
\]
defines an extension of \(\sigma\) to \(\Sbar\).
Every extension of \(\sigma\) to \(\Sbar\) on \(V\) is equal to
\(\rho_\chi\) for a unique \(\chi\in\C\).
Moreover, \((V,\rho_\chi)\) and \((V,\rho_{\chi'})\) are isomorphic
as \(\Sbar\)-modules if and only if \(\chi=\chi'\).

\item\label{transfer:parameters}
Let \(P\) be a simple \(\Kn\)-module and \(M\) a simple 
\(\sln\)-module which is not isomorphic to any $\Lambda^k\C^n$, $0\leq k\leq n-1$. The modules \(F(P,M^{(\chi)})\), \(\chi\in\C\),
are simple over \(\Sbar\).
\end{enumerate}
\end{lemma}

\begin{proof}
For \labelcref{transfer:simplicity}, fix \(\chi\in\C\). Since \(\Sn\) acts
trivially on \(\C_\chi\), the restriction of
\((A/B)\otimes_{\C}\C_\chi\) to \(\Sn\) is isomorphic to \(A/B\).
Thus $(A/B)\otimes_{\C}\C_\chi$ is simple over $\Sn$ and hence
also over $\Sbar$.
Taking \(\chi=0\) gives the assertion for \(A/B\).

For \labelcref{transfer:extensions}, let \(\rho\) be an extension of
\(\sigma\) to \(\Sbar\), and put \(T=\rho(D)-\rho_0(D)\).
For every \(Y\in\Sn\), we have \([D,Y]\in\Sn\). Since both
\(\rho\) and \(\rho_0\) restrict to \(\sigma\) on \(\Sn\),
\[
 [T,\sigma(Y)]
 =\rho([D,Y])-\rho_0([D,Y])=0.
\]
Thus \(T\in\operatorname{End}_{\Sn}(V)\). Since \(V\) is simple over
\(\Sn\) and \(U(\Sn)\) has at most countable dimension, the Schur's lemma
\cite[Section~2.8.9]{Dixmier1977} gives
\(T=\chi\operatorname{Id}_V\) for some \(\chi\in\C\).
For \(X\in\Sbar\), we have \(X-(\diver X)D\in\Sn\), and hence
\[
 \rho(X)-\rho_0(X)
 =(\diver X)\bigl(\rho(D)-\rho_0(D)\bigr)
 =\chi\,(\diver X)\operatorname{Id}_V.
\]
Conversely, this formula defines an extension \(\rho_\chi\) of \(\sigma\)
for every \(\chi\in\C\).

Suppose that \(\varphi:(V,\rho_\chi)\to(V,\rho_{\chi'})\) is an
\(\Sbar\)-module isomorphism. Its restriction to \(\Sn\) commutes
with \(\sigma\), so \(\varphi=a\operatorname{Id}_V\) for some $0\ne a\in\C$. Since
\(\varphi\rho_\chi(D)=\rho_{\chi'}(D)\varphi\) and 
\(\diver D=1\), we obtain \(\chi=\chi'\). 

For \labelcref{transfer:parameters}, note that
\(\Lambda^n\C^n\cong\Lambda^0\C^n\) as \(\sln\)-modules.
The hypothesis on \(M\) therefore allows us to apply
\cref{prop:simple-tensor-modules}\labelcref{tensor:zero-divergence-simplicity},
which gives the simplicity of \(F(P,M)\) over \(\Sn\).
For every \(\chi\in\C\), the restriction of \(F(P,M^{(\chi)})\)
to \(\Sn\) is isomorphic to \(F(P,M)\). Part~\labelcref{transfer:simplicity}
with \(B=0\) now gives the simplicity of \(F(P,M^{(\chi)})\)
over \(\Sbar\).
\end{proof}

\subsection{Weight multiplicities of tensor modules}
\label{sec:tensor-weight-multiplicities}

According to \cite{BBF2004} and
\cite[Lemma~2.1]{XL2023},
for each $\lambda=(\lambda_1,\ldots,\lambda_n)\in\C^n$, there is,
up to isomorphism, a unique simple weight $\Kn$-module $V$ with
$\lambda\in\Supp V$. It is given by
\begin{equation}\label{eq:weyl-factors}
 V\cong\bigotimes_{i=1}^{n}P_i,
 \qquad
 P_i=
 \begin{cases}
   \C[t_i], & \lambda_i\in\Z_{\geq 0},\\[2pt]
   \C[t_i^{\pm1}]/\C[t_i], & \lambda_i\in\Z_{<0},\\[2pt]
   t_i^{\lambda_i}\C[t_i^{\pm1}], & \lambda_i\notin\Z,
 \end{cases}
\end{equation}
and we denote this simple weight $K_n$-module by $\mathsf A_n(\lambda)$.
Note that, for any $\lambda\in\Z^n_{\geq 0}$, we have $\mathsf A_n(\lambda)=A_n$.

Let $F$ be the Fourier automorphism
of $\Kn$ given by $t_i\mapsto\partial_i$ and $\partial_i\mapsto-t_i$.
For any $K_n$-module $P$,
we denote by $P^F$ the twist of $P$ by the Fourier automorphism $F$.
For example, we have
\[
 A_n^F\cong \mathsf A_n(-{\bf 1}),\qquad
 \Supp A_n^F=\Z_{<0}^{n}.
\]
Here $\mathbf{1}=(1,\ldots,1)$. 

For $\lambda=(\lambda_1,\ldots,\lambda_n)\in\C^n$, set
\begin{align*}
  I^+(\lambda)&=\{1\leq i\leq n\mid\lambda_i\in\Z_{\geq0}\},\\
  I^-(\lambda)&=\{1\leq i\leq n\mid\lambda_i\in\Z_{<0}\},\\
  I^0(\lambda)&=\{1\leq i\leq n\mid\lambda_i\notin\Z\}.
\end{align*}
By \labelcref{eq:weyl-factors},
\begin{align*}
 \Supp \mathsf A_n(\lambda)
   &=\prod_{i=1}^{n}\Supp P_i\\
   &=\{\mu\in\lambda+\Z^n\mid
       \mu_i\geq0\ \text{for }i\in I^+(\lambda),\
       \mu_i<0\ \text{for }i\in I^-(\lambda)\}.
\end{align*}
Each $\mu\in\Supp \mathsf A_n(\lambda)$ has multiplicity one.

We regard $\mathsf A_n(\lambda)$ as a $\gl_n$-module by letting $E_{i,j}$
act as $t_i\partial_j$ for $1\leq i,j\leq n$. For $i\ne j$,
\labelcref{eq:weyl-factors} shows that $E_{i,j}$ acts locally nilpotently
if $i\in I^-(\lambda)$ or $j\in I^+(\lambda)$, and injectively otherwise.

Let $M$ be a weight $\gl_n$-module. For $\eta\in\h^*$,
\labelcref{eq:tensor-action} gives
\begin{align*}
 F(\mathsf A_n(\lambda),M)_\eta
   &=\bigoplus_{\nu\in\Supp M} \mathsf A_n(\lambda)_{\eta-\nu}\otimes M_\nu,\\
 \dim F(\mathsf A_n(\lambda),M)_\eta
   &=\sum_{\substack{\nu\in\Supp M\\\eta-\nu\in\Supp \mathsf A_n(\lambda)}}
       \dim M_\nu.
\end{align*}

Suppose now that $M$ is a simple Harish--Chandra $\gl_n$-module.
By \cite[Theorem~3.5]{GS2022}, all $\h$-weight spaces of
$F(\mathsf A_n(\lambda),M)$ are finite-dimensional if and only if
$E_{j,i}$ acts locally nilpotently on $M$ for every pair of
distinct indices $i,j\in\{1,\ldots,n\}$ such that
$i\notin I^-(\lambda)$ and $j\notin I^+(\lambda)$.

For $N=\mathsf A_n(\lambda)$ or $M$, let $\Delta_N^F$ consist of $\varepsilon_i-\varepsilon_j$ ($1\leq i,j\leq n$, $i\ne j$)
for which $E_{i,j}$ and $E_{j,i}$ both act locally nilpotently on $N$.
Let $\Delta_N^I$ consist of those for which both act injectively.
If $E_{i,j}$ is injective and $E_{j,i}$ is locally nilpotent on $N$,
put $\varepsilon_i-\varepsilon_j\in\Delta_N^-$ and
$\varepsilon_j-\varepsilon_i\in\Delta_N^+$.

For $N=\mathsf A_n(\lambda)$ and $i\ne j$, the root
$\varepsilon_i-\varepsilon_j$ belongs to $\Delta_N^F$ if
$i$ and $j$ both lie in $I^+(\lambda)$ or both lie in
$I^-(\lambda)$, and to $\Delta_N^I$ if both lie in $I^0(\lambda)$.
It belongs to $\Delta_N^+$ if $i\in I^0(\lambda)$ and
$j\in I^+(\lambda)$, or if $i\in I^-(\lambda)$ and
$j\in I^+(\lambda)\cup I^0(\lambda)$.
It belongs to $\Delta_N^-$ if $i\in I^+(\lambda)$ and
$j\in I^0(\lambda)\cup I^-(\lambda)$, or if
$i\in I^0(\lambda)$ and $j\in I^-(\lambda)$.

\begin{lemma}[{\cite[Theorem~3.5]{GS2022},
\cite[Lemma~3.8]{XL2023}}]
\label{lem:tensor-weight-multiplicities}
Let $\lambda\in\C^n$ and let $M$ be a simple weight
$\gl_n$-module. The following statements hold.
\begin{enumerate}[label=(\roman*),ref=(\roman*)]
\item\label{tensor-weight:finite-multiplicity}
Suppose that $M$ is a Harish--Chandra module.
Then all $\h$-weight spaces of $F(\mathsf A_n(\lambda),M)$ are
finite-dimensional if and only if
\begin{equation}\label{eq:finite-multiplicity}
  \Delta_{\mathsf A_n(\lambda)}^I\cup\Delta_{\mathsf A_n(\lambda)}^-
  \subseteq\Delta_M^F\cup\Delta_M^-.
\end{equation}

\item\label{tensor-weight:boundedness}
The module $F(\mathsf A_n(\lambda),M)$ is bounded if and only if
$M$ is finite-dimensional.
\end{enumerate}
\end{lemma}

\subsection{The de Rham complex}
\label{sec:the-tensor-de-rham-complex}

Let \(P\) be a \(\Kn\)-module and put
\(T_k(P)=F(P,\Lambda^k\C^n)\) for \(0\leq k\leq n\).
For \(0\leq k<n\), define
\[
 \pi_k:T_k(P)\longrightarrow T_{k+1}(P),\qquad
 \pi_k(p\otimes v)=\sum_{i=1}^n\partial_i p\otimes(e_i\wedge v).
\]
Then we have the the de Rham complex of \(\Wn\)-modules
\[
 0\longrightarrow T_0(P)\xrightarrow{\pi_0}T_1(P)
 \xrightarrow{\pi_1}\cdots\xrightarrow{\pi_{n-1}}T_n(P)
 \xrightarrow{\pi_n}0.
\]
For $1\leq k\leq n$, let  $ L_n(P,k)
  =\pi_{k-1}\bigl(T_{k-1}(P)\bigr)
  \subseteq T_k(P)$.



\begin{proposition}[\cite{LLZ2018,HL2026}]\label{prop:known-de-rham-factors}
Let $P$ be a simple $\Kn$-module and put
$\Delta P=\sum_{i=1}^n\partial_iP$.
\begin{enumerate}[label=(\roman*),ref=(\roman*)]
\item\label{de-rham:witt-degree-zero}
The $\Wn$-module $T_0(P)$ is simple if and only if
$P\not\cong\An$. If $P\cong\An$, then
$T_0(P)\cong\An$ as a $\Wn$-module.  $\C$ is
the unique nonzero proper $\Wn$-submodule of $\An$, and the
quotient $\An/\C$ is simple.

\item\label{de-rham:witt-factors}
For $1\leq k<n$, the $\Wn$-module $T_k(P)$ is not simple and has
the filtration
\[
  0\subsetneq L_n(P,k)\subseteq\ker\pi_k\subsetneq T_k(P).
\]
$L_n(P,k)$ is a simple $\Wn$-submodule of $T_k(P)$, and the
action of $\Wn$ on $\ker\pi_k/L_n(P,k)$ is trivial.

\item\label{de-rham:witt-top-degree}
$L_n(P,n)$ is a simple $\Wn$-submodule of $T_n(P)$, and the
action of $\Wn$ on $T_n(P)/L_n(P,n)$ is trivial. Hence
$T_n(P)$ is simple as a $\Wn$-module if and only if
$\Delta P=P$.

\item\label{de-rham:zero-divergence-degree-zero}
The $\Sn$-module $T_0(P)$ is simple if and only if
$P\not\cong\An$ and $\Delta P=P$.
If $P\not\cong\An$, then $\Delta P$ is the unique simple
$\Sn$-submodule of $T_0(P)=P$, and $\Sn$ acts trivially on
$P/\Delta P$. If $P\cong\An$, then $T_0(P)\cong\An$ as an
$\Sn$-module. $\C$ is the unique nonzero proper
$\Sn$-submodule of $\An$, and the quotient $\An/\C$ is simple.

\item\label{de-rham:zero-divergence-images}
For $1\leq k<n$, the $\Sn$-module $T_k(P)$ is not simple and has
the filtration
\[
  0\subsetneq L_n(P,k)\subseteq\ker\pi_k\subsetneq T_k(P).
\]
For $2\leq k<n$, $L_n(P,k)$ is a simple $\Sn$-submodule of
$T_k(P)$. For $k=1$, $\pi_0(\Delta P)$ is a simple
$\Sn$-submodule of $T_1(P)$.
The action of $\Sn$ on $\ker\pi_k/L_n(P,k)$ is trivial for
$1\leq k<n$.

\item\label{de-rham:zero-divergence-scalars}
As $\Sn$-modules, $T_n(P)\cong T_0(P)=P$. Under this identification,
$L_n(P,n)$ corresponds to $\Delta P$.
\end{enumerate}
\end{proposition}

\section{Classification of simple bounded weight $\Sbar$-modules}
\label{sec:the-exterior-square-module}

In this section, we will classify simple bounded weight $\Sbar$-modules.
In subsection~\ref{subsec:exterior-square-module}, we define the $A\bar{S}_n$-module structure on
the exterior square $\Lambda^2_{\An}\Wn$, which will be used in subsection~\ref{sec:construction-of-the-cover} to construct
an $A$-cover for each $\Sbar$-module $V$ with $\Sn V=V$.
In subsection~\ref{sec:differentiators-in-arbitrary-rank}, we give
the annihilators for bounded weight modules that will be used in subsection~\ref{sec:boundedness-of-the-cover} to prove that the $A$-cover of a bounded weight
module is bounded.

\subsection{The exterior square module}
\label{subsec:exterior-square-module}

Let $\mathfrak t=\bigoplus_{i=1}^n\C\partial_i$. Since $\Wn=\bigoplus_{i=1}^n\An\partial_i$, we have
\begin{equation*}
 \mathsf E:=\Lambda^2_{\An}\Wn
   =\bigoplus_{1\le a<b\le n}\An(\partial_a\wedge\partial_b)
   \cong\An\otimes_{\C}\Lambda^2\mathfrak t.
\end{equation*}
We write $fI$ for $f\otimes I$, where
$f\in\An$ and $I\in\Lambda^2\mathfrak t$. Then we have
$(fU)\wedge V=f(U\wedge V)=U\wedge(fV)$ for $U,V\in\Wn$.

For $1\leq a<b\leq n$, $f,g\in\An$, and
$X=\sum_{c=1}^n f_c\partial_c\in\Sbar$, define the actions of
$\An$ and $\Sbar$ on $\mathsf E$ by
\begin{align}
  g\cdot(f\partial_a\wedge\partial_b)
    &=gf\partial_a\wedge\partial_b,
    \label{eq:polynomial-action}\\
  X\cdot(f\partial_a\wedge\partial_b)
    &=X(f)\partial_a\wedge\partial_b
      -f\sum_{c=1}^n\partial_a(f_c)\partial_c\wedge\partial_b
      -f\sum_{c=1}^n\partial_b(f_c)\partial_a\wedge\partial_c.
    \label{eq:exterior-lie-action}
\end{align}

\begin{proposition}
\label{prop:compatible-exterior-square}
$\mathsf E$ is an $A\Sbar$-module under the actions
\labelcref{eq:polynomial-action} and \labelcref{eq:exterior-lie-action}.
\end{proposition}

\begin{proof}
For $X\in\Sbar$, $f\in\An$, and $B\in\mathsf E$,
\labelcref{eq:polynomial-action,eq:exterior-lie-action}
give $X\cdot(fB)=X(f)B+f(X\cdot B)$.
For $f,g\in\An$, by \labelcref{eq:exterior-lie-action} we have
\begin{align*}
 X\cdot\bigl((f\partial_a)\wedge(g\partial_b)\bigr)
 &=X(fg)\,\partial_a\wedge\partial_b
   +fg[X,\partial_a]\wedge\partial_b
   +fg\,\partial_a\wedge[X,\partial_b] \\
 &=[X,f\partial_a]\wedge(g\partial_b)
   +(f\partial_a)\wedge[X,g\partial_b].
\end{align*}
Hence, for all $U,V\in\Wn$, we have
$X\cdot(U\wedge V)=[X,U]\wedge V+U\wedge[X,V]$.
For $X,Y\in\Sbar$, we obtain
\begin{align*}
 &X\cdot\bigl(Y\cdot(U\wedge V)\bigr)
   -Y\cdot\bigl(X\cdot(U\wedge V)\bigr) \\
 &\quad=\bigl([X,[Y,U]]-[Y,[X,U]]\bigr)\wedge V
   +U\wedge\bigl([X,[Y,V]]-[Y,[X,V]]\bigr) \\
 &\quad=[[X,Y],U]\wedge V+U\wedge[[X,Y],V] \\
 &\quad=[X,Y]\cdot(U\wedge V).
\end{align*}
Since the elements $U\wedge V$ span $\mathsf E$, we know that $\mathsf E$ is an
$A\Sbar$-module.
\end{proof}

For $f\in\An$ and $1\leq a,b\leq n$, set
\[
  D_{a,b}(f)=\partial_b(f)\partial_a-\partial_a(f)\partial_b\in\Sn.
\]
Define the $\C$-linear map $q:\mathsf E\to\Sn$ by
\begin{equation}\label{eq:divergence-map}
  q(f\partial_a\wedge\partial_b)=D_{a,b}(f),
  \qquad f\in\An,\quad 1\leq a<b\leq n.
\end{equation}

\begin{proposition}\label{prop:equivariant-divergence-map}
The map $q:\mathsf E\to\Sn$ is a surjective $\Sbar$-module
homomorphism.
\end{proposition}

\begin{proof}
For $f,g\in\An$ and $1\leq a,b\leq n$, we have
$\diver(f\partial_a)=\partial_a(f)$,
$\diver(g\partial_b)=\partial_b(g)$ and
$[f\partial_a,g\partial_b]
=f\partial_a(g)\partial_b-g\partial_b(f)\partial_a$.
Hence, we obtain
\begin{align*}
  &\diver(g\partial_b)\,f\partial_a
   -\diver(f\partial_a)\,g\partial_b-[f\partial_a,g\partial_b]\\
  &\quad=\bigl(f\partial_b(g)+g\partial_b(f)\bigr)\partial_a
         -\bigl(g\partial_a(f)+f\partial_a(g)\bigr)\partial_b\\
  &\quad=\partial_b(fg)\partial_a-\partial_a(fg)\partial_b\\
  &\quad=D_{a,b}(fg).
\end{align*}
Since $(f\partial_a)\wedge(g\partial_b)=fg(\partial_a\wedge\partial_b)$,
\labelcref{eq:divergence-map} gives
$q\bigl((f\partial_a)\wedge(g\partial_b)\bigr)=D_{a,b}(fg)$.
It follows that for all $U,V\in\Wn$,
\begin{equation}\label{eq:q-on-bivectors}
  q(U\wedge V)=(\diver V)U-(\diver U)V-[U,V].
\end{equation}

Let $X\in\Sbar$. Since $\diver X\in\C$,
\labelcref{eq:divergence-bracket} gives
$\diver[X,U]=X(\diver U)$ for every $U\in\Wn$. Using \cref{eq:q-on-bivectors}, we obtain
\[
  q\bigl(X\cdot(U\wedge V)\bigr)
  =q([X,U]\wedge V)+q(U\wedge[X,V])
  =[X,q(U\wedge V)].
\]
Thus $q$ is an $\Sbar$-module homomorphism.

Fix $m\in\Z_{\geq0}$ and let $Y\in\Sn$ be of the form
\begin{equation}\label{e1}
  Y=\sum_{i=1}^{n} f_i\partial_i,
  \qquad
  f_i=\sum_{\substack{\alpha\in\Z_{\geq0}^{n}\\|\alpha|=m}}
      c_{i,\alpha}t^\alpha,
  \qquad c_{i,\alpha}\in\C.
\end{equation}
Since $\diver D=1$, $\diver Y=0$, and $[D,Y]=(m-1)Y/n$,
\labelcref{eq:q-on-bivectors} gives
\[
  q(Y\wedge D)=Y+[D,Y]=\frac{n+m-1}{n}\,Y.
\]
As $n\geq2$, we have $n+m-1\ne0$, and hence $Y\in\im q$.
Since all elements of the form \labelcref{e1} with $m\in\Z_{\geq0}$ span $\Sn$, $q$ is
surjective.
\end{proof}

\subsection{Annihilators for bounded weight modules}
\label{sec:differentiators-in-arbitrary-rank}

Let $\mathcal I=\{\partial_a\wedge\partial_b:1\leq a<b\leq n\}$.
For $I,J\in\Lambda^2\mathfrak t$, $f,g\in\An$, $m\in\Z_{\geq0}$,
and $1\leq j\leq n$, define
\begin{equation*}
  \varpi_{I,J}^{m,j}(f,g):
  =\sum_{s=0}^{m}(-1)^s\binom{m}{s}
    q(t_j^{m-s}fI)\,q(t_j^sgJ)\in U(\Sbar).
\end{equation*}
Thus we have
\begin{equation}\label{eq:differentiator-recurrence}
  \varpi_{I,J}^{m+1,j}(f,g)
  =\varpi_{I,J}^{m,j}(t_jf,g)-\varpi_{I,J}^{m,j}(f,t_jg).
\end{equation}

Let $V$ be a module over a Lie algebra $\mathfrak{g}$. We write
$\Ann_\mathfrak{g} V=\{u\in U(\mathfrak{g}):uV=0\}\subseteq U(\mathfrak{g})$.
Clearly, $\Ann_\mathfrak{g} V$ is an ideal of $U(\mathfrak{g})$.

We recall the following results.

\begin{lemma}[{\cite[Lemma~5.3]{HL2025}}]\label{ranktwo:uniform}
  Let $r\in\Z_{\geq1}$ and $V$ be a weight $\overline S_2$-module with weight multiplicities at most $r$.
Then there is an integer $m_0(r)$, depending only on $r$, such that
for every integer $m\geq m_0(r)$, every $j\in\{1,2\}$, and all
$f,g\in\C[t_1,t_2]$, we have
\begin{equation*}
  \sum_{s=0}^{m}(-1)^s\binom{m}{s}
    D_{1,2}(t_j^{m-s}f)\,D_{1,2}(t_j^sg)
    \in\Ann_{\overline S_2}V.
\end{equation*}
\end{lemma}

\begin{lemma}\label{lem:fixed-component-differentiators}
Let $r\in\Z_{\geq1}$ and $V$ be a weight $\Sbar$-module with weight multiplicities at most
$r$. Then there is a positive integer $m_1(r)$, depending only on $r$,
such that for every $I=\partial_i\wedge\partial_j$ with
$1\leq i<j\leq n$, we have
\[
  \varpi_{I,I}^{m,\ell}(f,g)\in\Ann_{\Sbar}V
  \qquad
  \bigl(f,g\in\An,\ \ell\in\{i,j\},\ m\geq m_1(r)\bigr).
\]
\end{lemma}

\begin{proof}
Identify $\overline S_2$ with the subalgebra
\[
  \bigl\{a\partial_i+b\partial_j :
    a,b\in\C[t_i,t_j],\ \partial_i(a)+\partial_j(b)\in\C\bigr\}
  \subseteq\Sbar.
\]
For $\gamma=(\gamma_k)_{k\notin\{i,j\}}\in\C^{n-2}$, put
\[
  V^{(\gamma)}
  =\bigoplus_{\substack{\lambda\in\Supp V\\
               \lambda_k=\gamma_k\ (k\notin\{i,j\})}} V_\lambda.
\]
Since $[d_k,\overline S_2]=0$ for $k\notin\{i,j\}$, each
$V^{(\gamma)}$ is an $\overline S_2$-submodule of $V$. For every
$\lambda\in\Supp V$ with $\lambda_k=\gamma_k$ for $k\notin\{i,j\}$,
we have $(V^{(\gamma)})_{(\lambda_i,\lambda_j)}=V_\lambda$
and $\dim V_\lambda\leq r$.
Thus \cref{ranktwo:uniform} shows that
there is an integer $m_0(r)$ such that 
\[
  \sum_{s=0}^{m}(-1)^s\binom{m}{s}
    D_{i,j}(t_i^{m-s}f)\,D_{i,j}(t_i^sg)
    \in\Ann_{\overline S_2} V^{(\gamma)}
\]
for all $\gamma\in\C^{n-2}$, $f,g\in\C[t_i,t_j]$, and
$m\geq m_0(r)$.
Since
$V=\bigoplus_{\gamma\in\C^{n-2}}V^{(\gamma)}$, using
\labelcref{eq:divergence-map}, we obtain
\[  \varpi_{I,I}^{m,i}(p,t_i^c)\in\Ann_{\Sbar}V
  \qquad
  \bigl(p\in\C[t_i,t_j],\ c\in\Z_{\geq0},\ m\geq m_0(r)\bigr).\]

For $X\in(\An\partial_i+\An\partial_j)\cap\Sn$,
\labelcref{eq:exterior-lie-action} gives
$X\cdot I=-(\diver X)I=0$. Since $q$ is an $\Sbar$-module homomorphism, we have
\[
  [X,D_{i,j}(u)]
  =[X,q(uI)]
  =q\bigl(X(u)I+u(X\cdot I)\bigr)
  =D_{i,j}(X(u))
  \qquad(u\in\An).
\]
Let $h\in\C[t_k:1\leq k\leq n,\ k\notin\{i,j\}]$ and
$p\in\C[t_i,t_j]$. Since $\partial_j(h)=0$, we have
$h\partial_j\in\Sn$. For $c\in\Z_{\geq0}$, $m\geq m_0(r)$, and
$0\leq s\leq m$, we have $h\partial_j(t_i^{m-s}p)=t_i^{m-s}h\partial_j(p)$
and $h\partial_j(t_i^{c+s})=0$.
Since $\varpi_{I,I}^{m,i}(p,t_i^c)\in\Ann_{\Sbar}V$, it follows that
\begin{align}
 &[h\partial_j,\varpi_{I,I}^{m,i}(p,t_i^c)] \notag\\
 &=\sum_{s=0}^{m}(-1)^s\binom{m}{s}
   \bigl[h\partial_j,\,
     D_{i,j}(t_i^{m-s}p)\,D_{i,j}(t_i^{c+s})\bigr] \notag\\
 &=\sum_{s=0}^{m}(-1)^s\binom{m}{s}
   [h\partial_j,D_{i,j}(t_i^{m-s}p)]\,D_{i,j}(t_i^{c+s}) \notag\\
 &\quad+\sum_{s=0}^{m}(-1)^s\binom{m}{s}
   D_{i,j}(t_i^{m-s}p)\,[h\partial_j,D_{i,j}(t_i^{c+s})] \notag\\
 &=\sum_{s=0}^{m}(-1)^s\binom{m}{s}
   D_{i,j}\bigl(t_i^{m-s}h\partial_j(p)\bigr)\,D_{i,j}(t_i^{c+s})
   \notag\\
 &=\varpi_{I,I}^{m,i}(h\partial_j(p),t_i^c)\in\Ann_{\Sbar}V.
 \label{eq:first-coefficient-commutator}
\end{align}
Since every monomial in $\An$ has the form $h\partial_j(p)$,
by \cref{eq:first-coefficient-commutator}, we obtain
\begin{equation}\label{eq:fixed-component-identity}
  \varpi_{I,I}^{m,i}(f,t_i^c)\in\Ann_{\Sbar}V
  \qquad
  \bigl(f\in\An,\ c\in\Z_{\geq0},\ m\geq m_0(r)\bigr).
\end{equation}

Let $m=m_0(r)+1$ and $f,g\in\An$. Since $\partial_j(\An)=\An$,
choose $p\in\An$ such that $\partial_j(p)=g$. Then
$D_{i,j}(p)\in(\An\partial_i+\An\partial_j)\cap\Sn$ and
\[
  D_{i,j}(p)(t_i)=g,
  \qquad
  [D_{i,j}(p),D_{i,j}(u)]
  =D_{i,j}\bigl(D_{i,j}(p)(u)\bigr)
  \qquad(u\in\An).
\]
For every $c\in\Z_{\geq0}$, \labelcref{eq:fixed-component-identity}
gives $\varpi_{I,I}^{m,i}(f,t_i^c)\in\Ann_{\Sbar}V$. Since $\Ann_{\Sbar}V$ is an ideal, we have
$[D_{i,j}(p),\varpi_{I,I}^{m,i}(f,t_i^c)]\in\Ann_{\Sbar}V$.
Using the identity
$(m-s)\binom{m}{s}=m\binom{m-1}{s}$ for $0\leq s<m$, we deduce from \labelcref{eq:fixed-component-identity} that
\begin{align}
 &\sum_{s=0}^{m}(-1)^s\binom{m}{s}
   [D_{i,j}(p),D_{i,j}(t_i^{m-s}f)]\,D_{i,j}(t_i^{c+s})
   \notag\\
 &=\sum_{s=0}^{m}(-1)^s\binom{m}{s}
   D_{i,j}\bigl(t_i^{m-s}D_{i,j}(p)(f)\bigr)\,
   D_{i,j}(t_i^{c+s}) \notag\\
 &\quad
   +m\sum_{s=0}^{m-1}(-1)^s\binom{m-1}{s}
    D_{i,j}(t_i^{m-1-s}gf)\,D_{i,j}(t_i^{c+s}) \notag\\
 &=\varpi_{I,I}^{m,i}\bigl(D_{i,j}(p)(f),t_i^c\bigr)
   +m\varpi_{I,I}^{m-1,i}(gf,t_i^c)
   \in\Ann_{\Sbar}V.
 \label{eq:first-factor-commutator}
\end{align}
For $0\leq s\leq m$, we also have
\[
  [D_{i,j}(p),D_{i,j}(t_i^{c+s})]
  =D_{i,j}\bigl(D_{i,j}(p)(t_i^{c+s})\bigr)
  =D_{i,j}\bigl(\partial_i(t_i^{c+s})g\bigr).
\]
Using
\labelcref{eq:first-factor-commutator}, we obtain
\begin{align}
  \Sigma_{i,j}^{m,c}(f,g)
  &:=\sum_{s=0}^{m}(-1)^s\binom{m}{s}
     D_{i,j}(t_i^{m-s}f)\,
     D_{i,j}\bigl(\partial_i(t_i^{c+s})g\bigr) \notag\\
  &=[D_{i,j}(p),\varpi_{I,I}^{m,i}(f,t_i^c)]
    -\varpi_{I,I}^{m,i}\bigl(D_{i,j}(p)(f),t_i^c\bigr) \notag\\
  &\quad-m\varpi_{I,I}^{m-1,i}(gf,t_i^c)
    \in\Ann_{\Sbar}V.
  \label{eq:second-factor-identity}
\end{align}
Since $\partial_i(t_i^{s+1})-t_i\partial_i(t_i^s)=t_i^s$ for
every $s\geq0$, \labelcref{eq:second-factor-identity} gives
\[
  \varpi_{I,I}^{m,i}(f,g)
  =\Sigma_{i,j}^{m,1}(f,g)-\Sigma_{i,j}^{m,0}(f,t_i g)
  \in\Ann_{\Sbar}V.
\]

Interchanging $i$ and $j$ gives
$\varpi_{-I,-I}^{m,j}(f,g)=\varpi_{I,I}^{m,j}(f,g)\in\Ann_{\Sbar}V$.
Set $m_1(r)=m_0(r)+1$. By \labelcref{eq:differentiator-recurrence}
and induction on $m$, we obtain
\[
  \varpi_{I,I}^{m,\ell}(f,g)\in\Ann_{\Sbar}V
  \qquad
  \bigl(f,g\in\An,\ \ell\in\{i,j\},\ m\geq m_1(r)\bigr).
\]
\end{proof}

For $1\leq j,c\leq n$ with $j\ne c$, define the linear map
$\mathsf{R}_{j,c}:\Lambda^2\mathfrak t\to\Lambda^2\mathfrak t$ by
\[
  \mathsf{R}_{j,c}(\partial_a\wedge\partial_b)
  =\delta_{a,j}\,\partial_c\wedge\partial_b
   +\delta_{b,j}\,\partial_a\wedge\partial_c
  \qquad(1\leq a<b\leq n).
\]

\begin{lemma}\label{lem:one-slot-propagation}
Let $r\in\Z_{\geq1}$, $1\leq j\leq n$,
$I,J\in\Lambda^2\mathfrak t$ and
$V$ be a weight $\Sbar$-module with weight multiplicities
at most $r$. Suppose that for some $m\in\Z_{\geq0}$,
\[
  \varpi_{I,J}^{m,j}(f,g)\in\Ann_{\Sbar}V
  \qquad\text{for all }f,g\in\An.
\]
Then for every $c\in\{1,\ldots,n\}\setminus\{j\}$
and all $f,g\in\An$,
\[
  \varpi_{\mathsf{R}_{j,c}(I),J}^{m+1,j}(f,g),\quad
  \varpi_{I,\mathsf{R}_{j,c}(J)}^{m+1,j}(f,g)
  \in\Ann_{\Sbar}V.
\]
\end{lemma}

\begin{proof}
Let $c\ne j$. For $\ell=1,2$, we have $t_j^\ell\partial_c\in\Sn$ and
$[t_j^\ell\partial_c,\partial_a]
=-\ell\delta_{a,j}t_j^{\ell-1}\partial_c$
for $1\leq a\leq n$.
Hence \labelcref{eq:exterior-lie-action} gives
$(t_j^\ell\partial_c)\cdot I
=-\ell t_j^{\ell-1}\mathsf{R}_{j,c}(I)$.
Since $q$ is an $\Sbar$-module homomorphism, we have
\begin{align*}
  [t_j^\ell\partial_c,q(fI)]
  &=q\bigl((t_j^\ell\partial_c)\cdot(fI)\bigr) \notag\\
  &=q\bigl(t_j^\ell\partial_c(f)I\bigr)
    -\ell q\bigl(t_j^{\ell-1}f\,\mathsf{R}_{j,c}(I)\bigr).
\end{align*}
Since $\partial_c(t_j)=0$, we have
\begin{align*}
  &[t_j^\ell\partial_c,\varpi_{I,J}^{m,j}(f,g)]\\
  &=\sum_{s=0}^{m}(-1)^s\binom{m}{s}
    \bigl[t_j^\ell\partial_c,\,
      q(t_j^{m-s}fI)\,q(t_j^s gJ)\bigr]\\
  &=\sum_{s=0}^{m}(-1)^s\binom{m}{s}
    [t_j^\ell\partial_c,q(t_j^{m-s}fI)]\,q(t_j^s gJ)\\
  &\quad+\sum_{s=0}^{m}(-1)^s\binom{m}{s}
    q(t_j^{m-s}fI)\,[t_j^\ell\partial_c,q(t_j^s gJ)]\\
  &=\sum_{s=0}^{m}(-1)^s\binom{m}{s}
    q\bigl(t_j^{m-s+\ell}\partial_c(f)I\bigr)\,q(t_j^s gJ)\\
  &\quad+\sum_{s=0}^{m}(-1)^s\binom{m}{s}
    q(t_j^{m-s}fI)\,q\bigl(t_j^{s+\ell}\partial_c(g)J\bigr)\\
  &\quad-\ell\sum_{s=0}^{m}(-1)^s\binom{m}{s}
    q\bigl(t_j^{m-s+\ell-1}f\,\mathsf{R}_{j,c}(I)\bigr)\,q(t_j^s gJ)\\
  &\quad-\ell\sum_{s=0}^{m}(-1)^s\binom{m}{s}
    q(t_j^{m-s}fI)\,q\bigl(t_j^{s+\ell-1}g\,\mathsf{R}_{j,c}(J)\bigr)\\
  &=\varpi_{I,J}^{m,j}\bigl(t_j^\ell\partial_c(f),g\bigr)
    +\varpi_{I,J}^{m,j}\bigl(f,t_j^\ell\partial_c(g)\bigr)\\
  &\quad-\ell\varpi_{\mathsf{R}_{j,c}(I),J}^{m,j}(t_j^{\ell-1}f,g)
    -\ell\varpi_{I,\mathsf{R}_{j,c}(J)}^{m,j}(f,t_j^{\ell-1}g).
\end{align*}
Taking $\ell=1,2$, we obtain
\begin{align}
  &\varpi_{\mathsf{R}_{j,c}(I),J}^{m,j}(f,g)
   +\varpi_{I,\mathsf{R}_{j,c}(J)}^{m,j}(f,g) \notag\\
  &\quad=\varpi_{I,J}^{m,j}\bigl(t_j\partial_c(f),g\bigr)
        +\varpi_{I,J}^{m,j}\bigl(f,t_j\partial_c(g)\bigr) \notag\\
  &\qquad-[t_j\partial_c,\varpi_{I,J}^{m,j}(f,g)]
    \in\Ann_{\Sbar}V, \label{eq:shear-order-relation}\\[4pt]
  &\varpi_{\mathsf{R}_{j,c}(I),J}^{m,j}(t_jf,g)
   +\varpi_{I,\mathsf{R}_{j,c}(J)}^{m,j}(f,t_jg) \notag\\
  &\quad=\frac{1}{2}\Bigl(
     \varpi_{I,J}^{m,j}\bigl(t_j^2\partial_c(f),g\bigr)
    +\varpi_{I,J}^{m,j}\bigl(f,t_j^2\partial_c(g)\bigr) \notag\\
  &\qquad\qquad
    -[t_j^2\partial_c,\varpi_{I,J}^{m,j}(f,g)]\Bigr)
    \in\Ann_{\Sbar}V. \label{eq:shear-shifted-relation}
\end{align}

Subtracting \labelcref{eq:shear-order-relation} at $(f,t_jg)$
from \labelcref{eq:shear-shifted-relation} and using
\labelcref{eq:differentiator-recurrence}, we get
\[
  \varpi_{\mathsf{R}_{j,c}(I),J}^{m+1,j}(f,g)
  =\varpi_{\mathsf{R}_{j,c}(I),J}^{m,j}(t_jf,g)
   -\varpi_{\mathsf{R}_{j,c}(I),J}^{m,j}(f,t_jg)
  \in\Ann_{\Sbar}V.
\]
Subtracting \labelcref{eq:shear-shifted-relation} from
\labelcref{eq:shear-order-relation} at $(t_jf,g)$ gives
\[
  \varpi_{I,\mathsf{R}_{j,c}(J)}^{m+1,j}(f,g)
  =\varpi_{I,\mathsf{R}_{j,c}(J)}^{m,j}(t_jf,g)
   -\varpi_{I,\mathsf{R}_{j,c}(J)}^{m,j}(f,t_jg)
  \in\Ann_{\Sbar}V.
\]
\end{proof}

\begin{theorem}\label{thm:uniform-differentiators}
Let $r\in\Z_{\geq1}$ and let $V$ be a weight $\Sbar$-module
with weight multiplicities at most $r$.
Then there exists a positive integer $M$, depending only on $r$,
such that
\[
  \varpi_{I,J}^{M,j}(f,g)\in\Ann_{\Sbar}V
  \qquad(1\leq j\leq n,\ I,J\in\mathcal I,\ f,g\in\An).
\]
\end{theorem}

\begin{proof}
Let $m_1(r)$ be as in \cref{lem:fixed-component-differentiators}.
We prove the assertion for $j=1$ because the same argument applies to every $1\leq j\leq n$.
If $n=2$, then
$\mathcal I=\{\partial_1\wedge\partial_2\}$, so the assertion follows
from \cref{lem:fixed-component-differentiators}.

Suppose that $n\geq3$. Put $I=\partial_1\wedge\partial_k$
and $J=\partial_1\wedge\partial_c$, where $k,c\in\{2,\ldots,n\}$.
If $k=c$, then $I=J$, and \cref{lem:fixed-component-differentiators}
gives $\varpi_{I,I}^{m,1}(f,g)\in\Ann_{\Sbar}V$
for $f,g\in\An$ and $m\geq m_1(r)$.
Suppose that $k\ne c$, and put
$K=\mathsf{R}_{1,c}(I)=\partial_c\wedge\partial_k$.
By \cref{lem:fixed-component-differentiators},
$\varpi_{I,I}^{m_1(r),1}(f,g)\in\Ann_{\Sbar}V$ for all $f,g\in\An$.
It follows from \cref{lem:one-slot-propagation} that
\begin{equation}\label{eq:mixed-bivector-annihilation}
  \varpi_{K,I}^{m_1(r)+1,1}(f,g),\quad
  \varpi_{I,K}^{m_1(r)+1,1}(f,g)\in\Ann_{\Sbar}V
  \qquad(f,g\in\An).
\end{equation}
Let $m\geq m_1(r)+1$. By \labelcref{eq:differentiator-recurrence}
and \labelcref{eq:mixed-bivector-annihilation}, we have
\[
  \varpi_{K,I}^{m,1}(f,g),\quad
  \varpi_{I,K}^{m,1}(f,g)\in\Ann_{\Sbar}V
  \qquad(f,g\in\An).
\]
Since $(t_k\partial_c)\cdot I=-J$ and $\partial_c(t_1)=0$, we have
\begin{align}
  &\varpi_{J,I}^{m,1}(f,g)+\varpi_{I,J}^{m,1}(f,g) \notag\\
  &=\sum_{s=0}^{m}(-1)^s\binom{m}{s}
    \Bigl(q(t_1^{m-s}fJ)\,q(t_1^sgI)
         +q(t_1^{m-s}fI)\,q(t_1^sgJ)\Bigr) \notag\\
  &=\sum_{s=0}^{m}(-1)^s\binom{m}{s}
    q\bigl(t_1^{m-s}t_k\partial_c(f)I\bigr)\,q(t_1^sgI) \notag\\
  &\quad+\sum_{s=0}^{m}(-1)^s\binom{m}{s}
    q(t_1^{m-s}fI)\,q\bigl(t_1^st_k\partial_c(g)I\bigr) \notag\\
  &\quad-\sum_{s=0}^{m}(-1)^s\binom{m}{s}
    \bigl[t_k\partial_c,\,q(t_1^{m-s}fI)\,q(t_1^sgI)\bigr] \notag\\
  &=\varpi_{I,I}^{m,1}\bigl(t_k\partial_c(f),g\bigr)
    +\varpi_{I,I}^{m,1}\bigl(f,t_k\partial_c(g)\bigr) \notag\\
  &\quad-[t_k\partial_c,\varpi_{I,I}^{m,1}(f,g)]
    \in\Ann_{\Sbar}V.
  \label{eq:shared-coordinate-first}
\end{align}
Similarly, since $(t_1t_k\partial_c)\cdot I=-t_kK-t_1J$, we have
\begin{align}
  &\varpi_{J,I}^{m,1}(t_1f,g)+\varpi_{I,J}^{m,1}(f,t_1g) \notag\\
  &=\sum_{s=0}^{m}(-1)^s\binom{m}{s}
    \Bigl(q(t_1^{m-s+1}fJ)\,q(t_1^sgI)
         +q(t_1^{m-s}fI)\,q(t_1^{s+1}gJ)\Bigr) \notag\\
  &=\sum_{s=0}^{m}(-1)^s\binom{m}{s}
    q\bigl(t_1^{m-s+1}t_k\partial_c(f)I\bigr)\,q(t_1^sgI) \notag\\
  &\quad+\sum_{s=0}^{m}(-1)^s\binom{m}{s}
    q(t_1^{m-s}fI)\,q\bigl(t_1^{s+1}t_k\partial_c(g)I\bigr) \notag\\
  &\quad-\sum_{s=0}^{m}(-1)^s\binom{m}{s}
    \bigl[t_1t_k\partial_c,\,q(t_1^{m-s}fI)\,q(t_1^sgI)\bigr] \notag\\
  &\quad-\sum_{s=0}^{m}(-1)^s\binom{m}{s}
    \Bigl(q(t_1^{m-s}t_kfK)\,q(t_1^sgI)
         +q(t_1^{m-s}fI)\,q(t_1^st_kgK)\Bigr) \notag\\
  &=\varpi_{I,I}^{m,1}\bigl(t_1t_k\partial_c(f),g\bigr)
    +\varpi_{I,I}^{m,1}\bigl(f,t_1t_k\partial_c(g)\bigr) \notag\\
  &\quad-[t_1t_k\partial_c,\varpi_{I,I}^{m,1}(f,g)]
    -\varpi_{K,I}^{m,1}(t_kf,g)
    -\varpi_{I,K}^{m,1}(f,t_kg)
    \in\Ann_{\Sbar}V.
  \label{eq:shared-coordinate-second}
\end{align}
Subtracting \labelcref{eq:shared-coordinate-second} from
\labelcref{eq:shared-coordinate-first} evaluated at $(t_1f,g)$ gives
\[
  \varpi_{I,J}^{m+1,1}(f,g)
  =\varpi_{I,J}^{m,1}(t_1f,g)-\varpi_{I,J}^{m,1}(f,t_1g)
  \in\Ann_{\Sbar}V.
\]
Since $m\geq m_1(r)+1$ is arbitrary, for every $I,J\in \left\{ \partial _1\land \partial _a \middle| a=2,\cdots ,n \right\}$, we have
\begin{equation}\label{eq:shared-coordinate-annihilation}
  \varpi_{I,J}^{\ell,1}(f,g)\in\Ann_{\Sbar}V
  \qquad(f,g\in\An,\ \ell\geq m_1(r)+2).
\end{equation}

Finally, for $2\leq a<b\leq n$, we have
$\partial_a\wedge\partial_b
=\mathsf{R}_{1,a}(\partial_1\wedge\partial_b)$.
Hence, using \cref{lem:one-slot-propagation} and
\labelcref{eq:differentiator-recurrence}, we deduce from
\cref{eq:shared-coordinate-annihilation} that
$\varpi_{I,J}^{M,1}(f,g)\in\Ann_{\Sbar}V$
for $I,J\in\mathcal I$ and $f,g\in\An$,
where $M=m_1(r)+4$.
\end{proof}

\subsection{Construction of the $A$-cover}
\label{sec:construction-of-the-cover}

Let $V$ be any $\Sbar$-module. 
We define the $\Sbar$-action and the $\An$-action on
$\mathsf{E}\otimes V$ by
\begin{align}
  X\cdot(B\otimes v)
    &=(X\cdot B)\otimes v+B\otimes Xv,
    \label{eq:cover-lie-action}\\
  f\cdot(B\otimes v)
    &=(fB)\otimes v,
    \notag
\end{align}
where $X\in\Sbar$, $f\in\An$, $B\in\mathsf{E}$, and $v\in V$.
Thus $\mathsf E\otimes V$ is an $A\Sbar$-module.
Define the linear evaluation map
\begin{equation}\label{eq:evaluation}
 \theta:\mathsf{E}\otimes V\longrightarrow V,\qquad
 \theta(B\otimes v)=q(B)v,
\end{equation}
where $B\in\mathsf{E}$, and $v\in V$.

Put
\begin{align*}
  K(V)
    &=\{u\in\mathsf{E}\otimes V:
        \theta(fu)=0\text{ for every }f\in\An\},\\
  \widehat V
    &=(\mathsf{E}\otimes V)/K(V).
\end{align*}

\begin{proposition}\label{prop:cover-equivariance}
\begin{enumerate}[label=(\roman*),ref=(\roman*)]
\item
The map $\theta$ is an $\Sbar$-module homomorphism with image $\Sn V$.

\item
The space $K(V)$ is an $A\Sbar$-submodule of $\mathsf E\otimes V$.
Hence $\widehat V$ is an $A\Sbar$-module.

\item
The map $\theta$ induces a surjective $\Sbar$-module homomorphism
$\widehat\theta:\widehat V\to\Sn V$.

\item
If $V$ is a weight $\Sbar$-module, then so is $\widehat V$.
\end{enumerate}
\end{proposition}

\begin{proof}
\begin{enumerate}[label=(\roman*)]
\item
For $X\in\Sbar$, $B\in\mathsf E$, and $v\in V$,
\cref{prop:equivariant-divergence-map} and
\labelcref{eq:evaluation} give
\begin{align*}
  \theta\bigl(X\cdot(B\otimes v)\bigr)
    &=q(X\cdot B)v+q(B)Xv\\
    &=[X,q(B)]v+q(B)Xv\\
    &=X\bigl(q(B)v\bigr)
     =X\theta(B\otimes v).
\end{align*}
Thus $\theta$ is an $\Sbar$-module homomorphism. Since
$q(\mathsf E)=\Sn$, we have $\im\theta=\Sn V$.

\item
Let $u\in K(V)$. For $g\in\An$, we have
\[
  \theta\bigl(f(gu)\bigr)=\theta\bigl((fg)u\bigr)=0
  \qquad(f\in\An).
\]
Hence $gu\in K(V)$. For $X\in\Sbar$ and $f\in\An$, we have
\begin{align*}
  \theta\bigl(f(X\cdot u)\bigr)
    &=\theta\bigl(X\cdot(fu)\bigr)-\theta\bigl(X(f)u\bigr)\\
    &=X\theta(fu)-\theta\bigl(X(f)u\bigr)=0.
\end{align*}
 Thus $X\cdot u\in K(V)$.
It follows that $K(V)$ is an $A\Sbar$-submodule of $\mathsf E\otimes V$
and that $\widehat V$ is an $A\Sbar$-module.

\item
By definition, we see
$K(V)\subseteq\ker\theta$. Hence $\theta$ induces the
$\Sbar$-module homomorphism
\[
  \widehat\theta:\widehat V\longrightarrow\Sn V,\qquad
  \widehat\theta(u+K(V))=\theta(u)
  \qquad(u\in\mathsf E\otimes V).
\]

\item
Since both $\mathsf E$ and $V$ are weight $\Sbar$-modules,
$\mathsf E\otimes V$ is a weight $\Sbar$-module by
\labelcref{eq:cover-lie-action}. Since $K(V)$ is $\h$-stable,
$\widehat V$ is a weight $\Sbar$-module.
\end{enumerate}
\end{proof}

\begin{definition}\label{def:a-cover}
Let $V$ be an $\Sbar$-module such that $\Sn V=V$.
The $A\Sbar$-module $\widehat V=(\mathsf E\otimes V)/K(V)$
is called the $A$-cover of $V$.
\end{definition}

\subsection{Boundedness of the $A$-cover}
\label{sec:boundedness-of-the-cover}

\begin{theorem}\label{thm:bounded-cover}
Let $r\in\Z_{\geq1}$, and let $V$ be a weight $\Sbar$-module
with weight multiplicities at most $r$. Suppose that $\Sn V=V$.
Then the $A$-cover $\widehat V$ is a bounded weight module.
\end{theorem}

\begin{proof}
Since $\Sn V=V$, \cref{prop:cover-equivariance} gives a surjective
$\Sbar$-module homomorphism $\widehat\theta:\widehat V\to V$.

Choose a positive integer $M$ depending only on $r$ as in
\cref{thm:uniform-differentiators}. Let $X_M$ be the subspace of
$\mathsf E$ spanned by the elements $t^\alpha I$ with
$I\in\mathcal I$, $\alpha\in\Z_{\geq0}^n$, and
$0\leq\alpha_j<M$ for $1\leq j\leq n$. These elements are linearly
independent, so $\dim X_M=\binom{n}{2}M^n$. We claim that
\begin{equation}\label{eq:cover-finite-span}
  \mathsf E\otimes V=(X_M\otimes V)+K(V).
\end{equation}

Since $q(\mathsf E)=\Sn$ and $\Sn V=V$, the elements
$q(t^\beta J)v$ with $\beta\in\Z_{\geq0}^n$, $J\in\mathcal I$,
and $v\in V$ span $V$. It therefore suffices to prove that
\[
  t^\alpha I\otimes q(t^\beta J)v\in(X_M\otimes V)+K(V)
\]
for all $\alpha,\beta\in\Z_{\geq0}^n$, $I,J\in\mathcal I$, and $v\in V$.
We proceed by induction on $|\alpha|$. If $\alpha_j<M$ for every
$1\leq j\leq n$, then $t^\alpha I\in X_M$. Otherwise, choose
$1\leq j\leq n$ such that $\alpha_j\geq M$ and put
\[
  u=\sum_{s=0}^{M}(-1)^s\binom{M}{s}
    t^{\alpha-s\varepsilon_j}I
    \otimes q(t^{\beta+s\varepsilon_j}J)v.
\]
By \cref{thm:uniform-differentiators},
for every $\gamma\in\Z_{\geq0}^n$, we have
\begin{align*}
  \theta(t^\gamma u)
    &=\sum_{s=0}^{M}(-1)^s\binom{M}{s}
      q(t^{\alpha+\gamma-s\varepsilon_j}I)
      q(t^{\beta+s\varepsilon_j}J)v\\
    &=\varpi_{I,J}^{M,j}
      (t^{\alpha+\gamma-M\varepsilon_j},t^\beta)v
     =0.
\end{align*}
It follows that $\theta(fu)=0$ for every $f\in\An$.
Thus $u\in K(V)$, and we have
\begin{equation}\label{eq:cover-reduction}
  t^\alpha I\otimes q(t^\beta J)v
  \equiv
  \sum_{s=1}^{M}(-1)^{s+1}\binom{M}{s}
    t^{\alpha-s\varepsilon_j}I
    \otimes q(t^{\beta+s\varepsilon_j}J)v
  \pmod{K(V)}.
\end{equation}
For $1\leq s\leq M$, we have
$|\alpha-s\varepsilon_j|=|\alpha|-s<|\alpha|$.
Hence each term on the right of \labelcref{eq:cover-reduction}
belongs to $(X_M\otimes V)+K(V)$ by induction.
This proves \labelcref{eq:cover-finite-span}.

By \labelcref{eq:cover-finite-span}, the quotient map
$\mathsf E\otimes V\to\widehat V$ restricts to a surjection
$X_M\otimes V\to\widehat V$. 
Note that,
for
$1\leq a<b\leq n$, the weight of
$t^\alpha\partial_a\wedge\partial_b$ is
$\alpha-\varepsilon_a-\varepsilon_b$. Thus, for every $\lambda\in\h^*$,
\begin{align*}
  \dim\widehat V_\lambda
    &\leq \dim(X_M\otimes V)_\lambda\\
    &=\sum_{1\leq a<b\leq n}
      \ \sum_{\substack{\alpha\in\Z_{\geq0}^n\\
                        0\leq\alpha_j<M\ (1\leq j\leq n)}}
      \dim V_{\lambda-\alpha+\varepsilon_a+\varepsilon_b}\\
    &\leq\binom{n}{2}M^n r.
\end{align*}
\end{proof}

\subsection{Simple bounded $\Sbar$-modules}
\label{sec:the-compatible-action-algebra-and-taylor-separation}

Regard $\An$ as an abelian Lie algebra. For
$\mathfrak g\in\{\Wn,\Sbar\}$, the bracket on
$\An\rtimes\mathfrak g$ is given by
\[
  [f+X,g+Y]=X(g)-Y(f)+[X,Y]
  \qquad(f,g\in\An,\ X,Y\in\mathfrak g).
\]
For $u,v\in U(\An\rtimes\mathfrak g)$, we write $u\cdot v$
for their product in $U(\An\rtimes\mathfrak g)$.
We denote by $1_{\An}$ the constant polynomial $1$ in $\An$
and by $1$ the identity element of $U(\An\rtimes\mathfrak g)$.
Put
\begin{align*}
  \mathcal W_n
    &=U(\An\rtimes\Wn)\big/
      \big\langle 1_{\An}-1,\ f\cdot g-fg\mid f,g\in\An\big\rangle,\\
  \overline{\mathcal S}_n
    &=U(\An\rtimes\Sbar)\big/
      \big\langle 1_{\An}-1,\ f\cdot g-fg\mid f,g\in\An\big\rangle.
\end{align*}

Let $V$ be a $\mathcal{ W}_n$-module or an $\overline{\mathcal{ S}}_n$-module.
The relation
$Xf-fX=X(f)$ gives
\[
  X(fv)=X(f)v+f(Xv)
  \qquad(X\in\mathfrak g,\ f\in\An,\ v\in V).
\]
Thus, by \labelcref{eq:compatible-actions}, 
$\mathcal W_n$-modules are precisely $A\Wn$-modules, and
$\overline{\mathcal S}_n$-modules are precisely $A\Sbar$-modules.

By the PBW theorem and the defining relations, we have the
vector-space isomorphisms
\[
  \An\otimes_{\C}U(\Sbar)\cong\overline{\mathcal S}_n,
  \qquad
  \An\otimes_{\C}U(\Wn)\cong\mathcal W_n.
\]
Hence $\overline{\mathcal S}_n$ is a subalgebra of $\mathcal W_n$.

Let $\mathfrak m$ be the maximal ideal of $\An$ generated by $t_1,\ldots,t_n$.
Put
\begin{align*}
  \mathfrak j_n
    &=\Sbar\cap\mathfrak m\Wn
      =\left\{\sum_{b=1}^{n}f_b\partial_b\in\Sbar
        \ \middle|\ f_b(0)=0\text{ for }1\leq b\leq n\right\},\\
  \mathfrak j_n^+
    &=\Sbar\cap\mathfrak m^2\Wn
      =\left\{\sum_{b=1}^{n}f_b\partial_b\in\Sn
        \ \middle|\ f_b\in\mathfrak m^2\text{ for }1\leq b\leq n
        \right\}.
\end{align*}

We have a surjective Lie algebra homomorphism from $\mathfrak j_n$ to $\gl_n$:
\[
  \mathfrak j_n\longrightarrow\gl_n,\qquad
  \sum_{b=1}^{n}f_b\partial_b
  \longmapsto
  \sum_{a=1}^{n}\sum_{b=1}^{n}\partial_a(f_b)(0)E_{a,b}.
\]
Its kernel is $\mathfrak j_n^+$. Hence
\[
  \mathfrak j_n/\mathfrak j_n^+\cong\gl_n,\qquad
  t_a\partial_b+\mathfrak j_n^+\longmapsto E_{a,b}
  \qquad(1\leq a,b\leq n).
\]

\begin{proposition}
\label{prop:restricted-taylor}
There is an associative algebra isomorphism
\begin{equation}\label{eq:restricted-taylor}
  \overline{\mathcal S}_n\cong\Kn\otimes U(\mathfrak j_n).
\end{equation}
\end{proposition}

\begin{proof}
By \cite[(3.1)--(3.3) and Lemmas~3.1--3.3]{XL2023}
(see also \cite[Theorem~3.1]{BIN2023}), there is an
associative algebra isomorphism
\[
  \Psi:\mathcal W_n\xrightarrow{\sim}\Kn\otimes U(\mathfrak m\Wn)
\]
given by
\begin{equation}\label{eq:taylor-map}
  \begin{aligned}
    \Psi(f)&=f\otimes1,\\
    \Psi(t^\alpha\partial_i)
      &=t^\alpha\partial_i\otimes1+
        \sum_{\substack{0\leq\beta\leq\alpha\\\beta\ne\alpha}}
        \binom{\alpha}{\beta}t^\beta\otimes(t^{\alpha-\beta}\partial_i)
  \end{aligned}
\end{equation}
for $f\in\An$, $\alpha\in\Z_{\geq0}^n$ and $1\leq i\leq n$.
Here $\beta\leq\alpha$ means $\beta_j\leq\alpha_j$ for all $j$,
and $\binom{\alpha}{\beta}=\prod_{j=1}^n\binom{\alpha_j}{\beta_j}$.

Recall that $\Sbar=\Sn\rtimes\C D$, where $D=\frac1n\sum_{i=1}^n d_i$.
Note that $\Sn$ is spanned by
$D_{i,j}(t^\alpha)$ for all $1\leq i<j\leq n$ and
$\alpha\in\Z_{\geq0}^n$, and
\[
  \mathfrak j_n=\C D\oplus
  \Span_{\C}\{D_{i,j}(t^\alpha)\mid 1\leq i<j\leq n,\
    \alpha\in\Z_{\geq0}^n,\ |\alpha|\geq2\}.
\]
By \labelcref{eq:taylor-map}, we have
$\Psi(D)=D\otimes1+1\otimes D$.
For $1\leq i<j\leq n$ and $\alpha\in\Z_{\geq0}^n$,
using
\[
  \alpha_k\binom{\alpha-\varepsilon_k}{\beta}
  =(\alpha_k-\beta_k)\binom{\alpha}{\beta}
  \qquad(0\leq\beta\leq\alpha-\varepsilon_k),
\]
we obtain
\begin{align*}
  \Psi(D_{i,j}(t^\alpha))
    &=\Psi\bigl(\partial_j(t^\alpha)\partial_i\bigr)
      -\Psi\bigl(\partial_i(t^\alpha)\partial_j\bigr)\\
    &=D_{i,j}(t^\alpha)\otimes1\\
    &\quad+
      \sum_{\substack{0\leq\beta\leq\alpha-\varepsilon_j\\
                      |\alpha-\beta|\geq2}}
      \alpha_j\binom{\alpha-\varepsilon_j}{\beta}
      t^\beta\otimes t^{\alpha-\beta-\varepsilon_j}\partial_i
    -
      \sum_{\substack{0\leq\beta\leq\alpha-\varepsilon_i\\
                      |\alpha-\beta|\geq2}}
      \alpha_i\binom{\alpha-\varepsilon_i}{\beta}
      t^\beta\otimes t^{\alpha-\beta-\varepsilon_i}\partial_j\\
    &=D_{i,j}(t^\alpha)\otimes1
    +
      \sum_{\substack{0\leq\beta\leq\alpha\\
                      |\alpha-\beta|\geq2}}
      \binom{\alpha}{\beta}t^\beta\otimes
      \bigl(\partial_j(t^{\alpha-\beta})\partial_i
           -\partial_i(t^{\alpha-\beta})\partial_j\bigr)\\
    &=D_{i,j}(t^\alpha)\otimes1+
      \sum_{\substack{0\leq\beta\leq\alpha\\
                      |\alpha-\beta|\geq2}}
      \binom{\alpha}{\beta}t^\beta\otimes
      D_{i,j}(t^{\alpha-\beta}).
\end{align*}
Hence
$\Psi(\overline{\mathcal S}_n)\subseteq\Kn\otimes U(\mathfrak j_n)$.

Conversely, since $\Psi(t_i)=t_i\otimes1$ and
$\Psi(\partial_i)=\partial_i\otimes1$ for $1\leq i\leq n$,
we have $\Kn\otimes1\subseteq\Psi(\overline{\mathcal S}_n)$.
Hence $1\otimes D=\Psi(D)-D\otimes1
  \in\Psi(\overline{\mathcal S}_n)$.

For $1\leq i<j\leq n$ and $|\alpha|\geq2$, we have
\begin{align*}
  1\otimes D_{i,j}(t^\alpha)
    &=\Psi(D_{i,j}(t^\alpha))
      -D_{i,j}(t^\alpha)\otimes1\\
    &\quad-
      \sum_{\substack{0\leq\beta\leq\alpha,\ \beta\ne0\\
                      |\alpha-\beta|\geq2}}
      \binom{\alpha}{\beta}
      (t^\beta\otimes1)
      (1\otimes D_{i,j}(t^{\alpha-\beta})).
\end{align*}
It follows by induction on $|\alpha|$ that
$1\otimes D_{i,j}(t^\alpha)\in\Psi(\overline{\mathcal S}_n)$
for all $|\alpha|\geq2$.
Thus $1\otimes\mathfrak j_n\subseteq
\Psi(\overline{\mathcal S}_n)$, whence $\Kn\otimes U(\mathfrak j_n)
  \subseteq\Psi(\overline{\mathcal S}_n)$.
This proves \labelcref{eq:restricted-taylor}.
\end{proof}

For a $\Kn$-module $P$ and a $\gl_n$-module $M$, we regard the tensor
module $F(P,M)$ of \cref{sec:tensor-modules-and-the-finite-multiplicity-condition}
as an $A\Sbar$-module by restricting the $\Wn$-action to $\Sbar$.

We need the following result.

\begin{lemma}[{\cite[Lemma~3.5]{XL2023}}]\label{lem:weyl-weight-submodule}
Every nonzero weight $\Kn$-module contains a simple $\Kn$-submodule.
\end{lemma}

The following result is well-known.

\begin{lemma}\label{lem:tensor-product-factors}
Let $A$ and $B$ be unital associative algebras over $\C$, and assume
that $B$ has a countable basis.
\begin{enumerate}[label=(\arabic*),ref=(\arabic*)]
\item\label{tensor-factors:decomposition}
Suppose that $M$ is simple over $A\otimes B$ and that $V\subseteq M$
is a simple submodule for the subalgebra $B=\C\otimes B$.
Then $M\cong W\otimes V$ for some simple $A$-module $W$.

\item\label{tensor-factors:simplicity}
For a simple $A$-module $W$ and a simple $B$-module $V$, the
$A\otimes B$-module $W\otimes V$ is simple.
\end{enumerate}
\end{lemma}

\begin{theorem}\label{thm:bounded-compatible-modules}
Every simple bounded weight $A\Sbar$-module is isomorphic to
$F(\mathsf A_n(\lambda),M)$ for some $\lambda\in\C^n$ and some
finite-dimensional simple $\gl_n$-module $M$.
\end{theorem}

\begin{proof}
Let $V$ be a simple bounded weight $A\Sbar$-module.
By \cref{prop:restricted-taylor}, we may regard $V$ as a
simple $\Kn\otimes U(\mathfrak j_n)$-module.
Put
\[
  H=\Span_{\C}\{d_i\otimes1,1\otimes d_i
    \mid 1\leq i\leq n\}.
\]
Then $H$ is an abelian Lie subalgebra of $\Kn\otimes U(\mathfrak j_n)$ containing $\Psi(\h)$.
Fix $\eta\in\Supp V$. Since $HV_\eta\subseteq V_\eta$
and $\dim V_\eta<\infty$, $V_\eta$ contains a common
eigenvector $0\ne v$ of $H$.
Since the adjoint action of $H$ on
$\Kn\otimes U(\mathfrak j_n)$ is diagonalizable and
$V=(\Kn\otimes U(\mathfrak j_n))v$, the action of $H$
on $V$ is also diagonalizable.
Thus $V$ is both a weight $\Kn$-module and a weight
$\mathfrak j_n$-module.

By \cref{lem:weyl-weight-submodule}, $V$ contains a simple
weight $\Kn$-submodule $P$.
Hence \cref{lem:tensor-product-factors}\labelcref{tensor-factors:decomposition}
gives
\begin{equation}\label{eq:bounded-module-tensor-decomposition}
  V\cong P\otimes M
  \qquad\text{as $\Kn\otimes U(\mathfrak j_n)$-modules}
\end{equation}
for some simple $\mathfrak j_n$-module $M$.
Since $1\otimes\h$ acts diagonally on $P\otimes M$,
$M$ is a weight $\mathfrak j_n$-module.

Since $[nD,t^\alpha\partial_i]=(|\alpha|-1)t^\alpha\partial_i$,
we have
\[
  \mathfrak j_n=\bigoplus_{k\geq0}(\mathfrak j_n)_k,
  \qquad
  \mathfrak j_n^+=\bigoplus_{k\geq1}(\mathfrak j_n)_k,
\]
where $(\mathfrak j_n)_k=\{X\in\mathfrak j_n\mid[nD,X]=kX\}$.
Choose $0\ne w\in M$ such that $(nD)w=aw$ for some $a\in\C$.
For $X\in(\mathfrak j_n)_k$ and $u\in M$ with $(nD)u=bu$,
we have
\[
  (nD)(Xu)=[nD,X]u+X(nD)u=(b+k)Xu.
\]
Since $M=U(\mathfrak j_n)w$, all eigenvalues of $nD$ on $M$
belong to $a+\Z_{\geq0}$.
It follows that all eigenvalues of $nD$ on $\mathfrak j_n^+M$
belong to $a+\Z_{\geq1}$.
Hence $w\notin\mathfrak j_n^+M$.
Since $\mathfrak j_n^+$ is an ideal of $\mathfrak j_n$,
$\mathfrak j_n^+M$ is a proper submodule of $M$.
By the simplicity of $M$, we have $\mathfrak j_n^+M=0$.
Thus $M$ is a simple weight module over
$\mathfrak j_n/\mathfrak j_n^+\cong\gl_n$.

By \labelcref{eq:bounded-module-tensor-decomposition},
the action of $\overline{\mathcal S}_n$ on $V$ factors
through the surjection
\[
  \overline{\mathcal S}_n
  \xrightarrow{\ \Psi\ }\Kn\otimes U(\mathfrak j_n)
  \twoheadrightarrow\Kn\otimes U(\gl_n).
\]
Hence 
$V\cong F(P,M)$ as $A\Sbar$-modules.
By \labelcref{eq:weyl-factors}, $P\cong \mathsf A_n(\lambda)$
for some $\lambda\in\C^n$.
Since $V$ is bounded,
\cref{lem:tensor-weight-multiplicities}\labelcref{tensor-weight:boundedness}
gives $\dim M<\infty$.
\end{proof}

\begin{lemma}\label{lem:compatible-finite-length}
Let $V$ be a weight $A\Sbar$-module with $\Supp V\subseteq\lambda+\Z^n$
for some $\lambda\in\h^*$, and let $N\in\Z_{\geq1}$. If
$\dim V_\nu\leq N$ for every $\nu\in\h^*$, then $V$ has composition
length at most $2^nN$.
\end{lemma}

\begin{proof}
The proof is the same as that of \cite[Lemma~4.7]{XL2023},
with \cite[Theorem~3.9]{XL2023} replaced by
\cref{thm:bounded-compatible-modules}.
\end{proof}

\begin{theorem}\label{thm:tensor-quotient-reduction}
Every simple bounded weight $\Sbar$-module is one-dimensional or is
a simple $\Sbar$-quotient of $F(\mathsf A_n(\lambda),M)$ for some
$\lambda\in\C^n$ and some finite-dimensional simple $\gl_n$-module $M$.
\end{theorem}

\begin{proof}
Let $V$ be a simple bounded weight $\Sbar$-module. If $\Sn V=0$,
then $V$ is a simple module over the one-dimensional Lie algebra
$\Sbar/\Sn$, so $\dim V=1$. If $\Sn V\ne0$, then $\Sn V=V$ by
simplicity. By \cref{prop:cover-equivariance}(iii) and
\cref{thm:bounded-cover}, the $A$-cover $\widehat V$
is bounded and $\widehat\theta:\widehat V\to V$ is a
surjective $\Sbar$-module homomorphism.

Fix $\eta\in\Supp V$. Since $V=U(\Sbar)V_\eta$ and the adjoint
$\h$-weights of $\Sbar$ are integral, we have $\Supp V\subseteq\eta+\Z^n$.
By \labelcref{eq:exterior-lie-action}, $\Supp\mathsf E\subseteq\Z^n$.
Since $\widehat V$ is a quotient of $\mathsf E\otimes V$, we have
\[
  \Supp\widehat V\subseteq\Supp\mathsf E+\Supp V\subseteq\eta+\Z^n.
\]
By \cref{lem:compatible-finite-length}, $\widehat V$ has an
$A\Sbar$-composition series
\[
  0=V_0\subsetneq V_1\subsetneq\cdots\subsetneq V_k=\widehat V.
\]
Let
$s=\min\{i|1\leq i\leq k,\ \widehat\theta(V_i)\ne0\}$.
By the choice of $s$, we have $\widehat\theta(V_{s-1})=0$.
Since $\widehat\theta(V_s)$ is a nonzero $\Sbar$-submodule of the
simple module $V$, we have $\widehat\theta(V_s)=V$.
Hence
\begin{equation}\label{eq:cover-factor-surjection}
  V_s/V_{s-1}\twoheadrightarrow V,\qquad
  u+V_{s-1}\longmapsto\widehat\theta(u)
\end{equation}
is a surjective $\Sbar$-module homomorphism. By \cref{thm:bounded-compatible-modules}, the simple bounded weight
$A\Sbar$-module $V_s/V_{s-1}$ is isomorphic to $F(\mathsf A_n(\lambda),M)$
for some $\lambda\in\C^n$ and some finite-dimensional simple
$\gl_n$-module $M$. Under this isomorphism,
\labelcref{eq:cover-factor-surjection} gives a surjective
$\Sbar$-module homomorphism $F(\mathsf A_n(\lambda),M)\twoheadrightarrow V$, whence $V$ is a simple $\Sbar$-quotient of $F(\mathsf A_n(\lambda),M)$.
\end{proof}

\subsection{Explicit description}
\label{sec:the-explicit-bounded-families}

For each $\chi\in\C$, write $\C^{\gl}_\chi$
for the one-dimensional $\gl_n$-module with action
\[
 A\cdot z=\chi\tr(A)z,\qquad A\in\gl_n,\quad z\in\C.
\]
Thus $I_n$ acts on $\C^{\gl}_\chi$ as $n\chi$.
The $\Sbar$-module $\C_\chi$ has $\h$-weight $(\chi,\ldots,\chi)$.
For every $\Kn$-module $P$ and every $\gl_n$-module $M$,
by definition, we have the $\Sbar$-modules isomorphism
\begin{equation}
 F(P,M\otimes\C^{\gl}_\chi)
 \cong F(P,M)\otimes\C_\chi. \label{eq:density-twist}
\end{equation}

For any $\Kn$-module $P$, put
$\Delta P=\sum_{i=1}^{n}\partial_iP$. If $P$ is simple, we write
\[  R(P)=
  \begin{cases}
    \An/\C,  & P\cong\An,\\
    \Delta P,& P\cong A_n^F,\\
    P,       & \text{otherwise}.
  \end{cases}\]

\begin{proposition}\label{prop:exceptional-tensor-subquotients}
Let $P$ be a simple weight $\Kn$-module.
\begin{enumerate}[label=(\roman*),ref=(\roman*)]
\item
$\Delta P$ is an $\Sbar$-submodule of $T_0(P)=P$.
We have $\Delta P=P$ whenever $P\not\cong A_n^F$, and
\begin{equation*}
  A_n^F/\Delta A_n^F\cong\C_{-1}
  \qquad\text{as $\Sbar$-modules}.
\end{equation*}
The $\Sbar$-module $R(P)$ is simple.

\item
We have the following isomorphisms of $\Sbar$-modules
\begin{align*}
  L_n(P,1)&\cong
  \begin{cases}
    \An/\C,& P\cong\An,\\
    P,     & P\not\cong\An,
  \end{cases}\\
  L_n(P,n)&\cong\Delta P\otimes\C_1.
\end{align*}
For $2\leq k<n$, the $\Sbar$-module $L_n(P,k)$ is simple.

\item
For $0\leq k\leq n$ and $\chi\in\C$, every simple
$\Sbar$-subquotient of $T_k(P)\otimes\C_\chi$ is isomorphic
to one of the modules
\[
  \C_\mu,\qquad R(P)\otimes\C_\mu,\qquad
  L_n(P,j)\otimes\C_\mu\quad(2\leq j<n)
\]
for some $\mu\in\C$.
\end{enumerate}
\end{proposition}

\begin{proof}
Since $\Lambda^n\C^n\cong\C^{\gl}_1$ as $\gl_n$-modules,
\labelcref{eq:density-twist} gives an $\Sbar$-module isomorphism
\begin{align*}
  T_n(P)&\longrightarrow T_0(P)\otimes\C_1,\\
  p\otimes(e_1\wedge\cdots\wedge e_n)
    &\longmapsto p\otimes1.
\end{align*}
By the definition of $\pi_{n-1}$, we have
$L_n(P,n)=\im\pi_{n-1}=\Delta P\otimes\Lambda^n\C^n$.
By \cref{prop:known-de-rham-factors}\labelcref{de-rham:witt-top-degree},
$L_n(P,n)$ is a $\Wn$-submodule of $T_n(P)$. Hence, we have
$L_n(P,n)\cong\Delta P\otimes\C_1\subseteq T_0(P)\otimes\C_1$
as $\Sbar$-modules.
This shows that $L_n(P,n)\otimes\C_{-1}\cong\Delta P
\subseteq T_0(P)$ as $\Sbar$-modules.

Choose $\lambda\in\Supp P$ and write
$P\cong\bigotimes_{i=1}^{n}P_i$ as in \labelcref{eq:weyl-factors}.
If $\lambda_i\notin\Z_{<0}$ for some $i$, then
$\partial_iP_i=P_i$, so $\Delta P=\partial_iP=P$.
Otherwise, $P\cong \mathsf A_n(-\mathbf{1})\cong A_n^F$.
Identifying $A_n^F$ with $\mathsf A_n(-\mathbf{1})$, we have
\[
  \Delta A_n^F
  =\Span_{\C}\{t^{-\alpha}\mid
    \alpha\in\Z_{\geq1}^n,\ |\alpha|>n\}.
\]
Thus $\dim(A_n^F/\Delta A_n^F)=1$.
For $X=\sum_{i=1}^{n}f_i\partial_i\in\Sbar$ and $p\in A_n^F$,
we have
\begin{align*}
  Xp&=\sum_{i=1}^{n}f_i\partial_i p
     =\sum_{i=1}^{n}\partial_i(f_i p)
      -\sum_{i=1}^{n}\partial_i(f_i)p\\
    &=\sum_{i=1}^{n}\partial_i(f_i p)-(\diver X)p
     \equiv-(\diver X)p\pmod{\Delta A_n^F}.
\end{align*}
Hence $A_n^F/\Delta A_n^F\cong\C_{-1}$ as $\Sbar$-modules.
By
\cref{prop:known-de-rham-factors}\labelcref{de-rham:zero-divergence-degree-zero}, $R(P)$ is simple over $\Sn$, and hence also over $\Sbar$.
This proves (i).

Since $\pi_0$ is a $\Wn$-module homomorphism,
we have $\Wn$-module
isomorphism $P/\ker\pi_0\cong L_n(P,1)$. Moreover,
\[
  \ker\pi_0=\bigcap_{i=1}^{n}\ker(\partial_i|_P).
\]
By \labelcref{eq:weyl-factors}, $\ker\pi_0$ is zero unless
$P\cong\An$.
For $2\leq k<n$, $L_n(P,k)$
is simple over $\Sn$ by
\cref{prop:known-de-rham-factors}\labelcref{de-rham:zero-divergence-images},
and hence simple over $\Sbar$. This proves (ii).

By (i), the simple $\Sbar$-subquotients of $T_0(P)$ are,
up to isomorphism,
\[
  \begin{cases}
    \{R(P),\C_0\},    & P\cong\An,\\
    \{R(P),\C_{-1}\}, & P\cong A_n^F,\\
    \{R(P)\},         & \text{otherwise}.
  \end{cases}
\]
Tensoring with $\C_\chi$ gives (iii) for $k=0$.
The case $k=n$ follows from $T_n(P)\cong T_0(P)\otimes\C_1$.
Let $1\leq k<n$. By \cref{prop:known-de-rham-factors}\labelcref{de-rham:witt-factors},
we have a filtration of $\Wn$-modules
\begin{equation}\label{eq:de-rham-filtration}
  0\subsetneq L_n(P,k)\subseteq\ker\pi_k\subsetneq T_k(P),
\end{equation}
where $T_k(P)/\ker\pi_k\cong L_n(P,k+1)$ and
$\Wn\bigl(\ker\pi_k/L_n(P,k)\bigr)=0$.
\labelcref{eq:de-rham-filtration} 
gives a filtration of $\Sbar$-modules
\[
  0\subsetneq L_n(P,k)\otimes\C_\chi
  \subseteq(\ker\pi_k)\otimes\C_\chi
  \subsetneq T_k(P)\otimes\C_\chi.
\]
We have
\begin{align*}
  \frac{(\ker\pi_k)\otimes\C_\chi}
       {L_n(P,k)\otimes\C_\chi}
    &\cong\bigl(\ker\pi_k/L_n(P,k)\bigr)\otimes\C_\chi,\\
  \frac{T_k(P)\otimes\C_\chi}
       {(\ker\pi_k)\otimes\C_\chi}
    &\cong(T_k(P)/\ker\pi_k)\otimes\C_\chi\\
    &\cong L_n(P,k+1)\otimes\C_\chi
\end{align*}
as $\Sbar$-modules.
Since $\Wn$ acts trivially on $\ker\pi_k/L_n(P,k)$, every simple
$\Sbar$-subquotient of $\bigl(\ker\pi_k/L_n(P,k)\bigr)\otimes\C_\chi$ is isomorphic to $\C_\chi$.

For $j\in\{k,k+1\}$ with $2\leq j<n$, the module
$L_n(P,j)\otimes\C_\chi$ is simple by (ii).
For $j=1$ and $j=n$, respectively, we have
\begin{align*}
  L_n(P,1)\otimes\C_\chi
    &\cong (T_0(P)/\ker\pi_0)\otimes\C_\chi,\\
  L_n(P,n)\otimes\C_\chi
    &\cong\Delta P\otimes\C_{\chi+1}
      \subseteq T_0(P)\otimes\C_{\chi+1}.
\end{align*}
Thus the case $k=0$ applies to both modules.
(iii) follows.
\end{proof}

\begin{theorem}
\label{thm:bounded-families}
Let $n\geq2$. Up to isomorphism, the simple bounded weight
$\Sbar$-modules are precisely the modules in the following families.
\begin{enumerate}[label=(\roman*),ref=(\roman*)]
\item\label{bounded-family:characters} The one-dimensional $\Sbar$-modules $\C_\chi$, where $\chi\in\C$;
\item\label{bounded-family:tensors} The $\Sbar$-modules
$F(\mathsf A_n{(\lambda)},M^{(0)})\otimes\C_\chi$,
where $\lambda\in \C^n$, $\chi\in\C$ and $M$ is a finite-dimensional simple $\sln$-module
not isomorphic to any $\Lambda^k\C^n$ for $0\le k<n$;
\item\label{bounded-family:scalars} The $\Sbar$-modules
$R(\mathsf A_n(\lambda))\otimes\C_\chi$, where $\chi\in\C$ and $\lambda\in \C^n$ ;
\item\label{bounded-family:de-rham} The $\Sbar$-modules
$L_n(\mathsf A_n(\lambda),k)\otimes\C_\chi$, $2\le k<n$, where $\chi\in\C$ and $\lambda\in \C^n$ .
\end{enumerate}
\end{theorem}

\begin{proof}
Since $[\Sbar,\Sbar]=\Sn$ and every finite-dimensional simple
$\gl_n$-module is isomorphic to $M^{(0)}\otimes\C^{\gl}_\chi$
for some finite-dimensional simple $\sln$-module $M$ and some
$\chi\in\C$, the assertion follows from
\cref{transfer:constant-divergence}\labelcref{transfer:parameters},
\cref{lem:tensor-weight-multiplicities}\labelcref{tensor-weight:boundedness},
\cref{thm:tensor-quotient-reduction} and
\cref{prop:exceptional-tensor-subquotients}.
\end{proof}

\section{Classification of simple non-bounded Harish–Chandra modules}
\label{sec:parabolic-reduction}

\subsection{The parabolic top}
\label{sec:a-full-support-parabolic-top}

For finite-dimensional reductive Lie algebras, parabolic induction
reduces the classification of simple weight modules with
finite-dimensional weight spaces to the classification of
certain simple weight modules over Levi subalgebras~%
\cite{Fernando1990,DMP2000}.
For $\Sbar$, the support theorem of Penkov and
Serganova~\cite{PS1999} yields an analogue of
\cite[Theorem~2.7]{GS2022}.

For any subspace $\mathfrak a$ of $\Wn$ with
$[\h,\mathfrak a]\subseteq\mathfrak a$, put
\[
  \mathfrak a_\alpha
  =\{X\in\mathfrak a\mid [h,X]=\alpha(h)X
      \text{ for all }h\in\h\}
  \qquad(\alpha\in\h^*)
\]
and $\Delta(\mathfrak a)
=\{\alpha\in\h^*\setminus\{0\}\mid\mathfrak a_\alpha\ne0\}$.
Since $[d_i,t^\beta\partial_j]
=(\beta_i-\delta_{i,j})t^\beta\partial_j$
for $\beta\in\Z_{\geq0}^n$ and $1\leq i,j\leq n$,
we have $\Delta(\Wn)=\Delta(\Sbar)\subseteq\Z^n$. Thus, for any simple weight module $L$ over $\Wn$ or $\Sbar$,
we have $\Supp L\subseteq\mu+\Z^n$ for every $\mu\in\Supp L$.

Let $\gamma:\mathbb R^n\to\mathbb R$ be a real linear function.
For a weight module $V$ over $\Wn$ or $\Sbar$
with $\Supp V\subseteq\nu+\Z^n$, the height
of $\mu\in\Supp V$ relative to $\nu$ is $\gamma(\mu-\nu)$.
If $\nu\in\Supp V$ and $\gamma(\mu-\nu)\leq0$ for all $\mu\in\Supp V$,
we call
\[
  V^{\mathrm{top}}
  =\bigoplus_{\substack{\mu\in\Supp V\\\gamma(\mu-\nu)=0}}V_\mu
\]
the parabolic top of $V$. For the same $\gamma$, put
\begin{align*}
 \mathfrak l_W&=\h\oplus
   \bigoplus_{\substack{\alpha\in\Delta(\Wn)\\\gamma(\alpha)=0}}
        (\Wn)_\alpha,
 &\mathfrak u_W&=
   \bigoplus_{\substack{\alpha\in\Delta(\Wn)\\\gamma(\alpha)>0}}
        (\Wn)_\alpha,\\
 \mathfrak l_{\bar{S}}&=\mathfrak l_W\cap\Sbar,
 &\mathfrak u_{\bar{S}}&=\mathfrak u_W\cap\Sbar.
\end{align*}
Write $\mathfrak p_W=\mathfrak l_W\oplus\mathfrak u_W$ and
$\mathfrak p_{\bar{S}}=\mathfrak l_{\bar{S}}\oplus\mathfrak u_{\bar{S}}$.

For the given $\gamma$ and each $b\in\mathbb R$, put
\[
  B_b=B_b(\gamma)
  =\{i\in\{1,\ldots,n\}\mid\gamma(\varepsilon_i)=b\},
  \qquad
  m=m(\gamma)=|B_0|,
\]
and $\mathcal B_\gamma
  =\{B_b\mid b\in\mathbb R\setminus\{0\},\ B_b\ne\varnothing\}$.
Let
\[
  \gl_m=\Span_{\C}\{t_i\partial_j\mid i,j\in B_0\},
  \qquad
  \gl(B)=\Span_{\C}\{t_i\partial_j\mid i,j\in B\}
  \quad(B\in\mathcal B_\gamma),
\]
and $\mathfrak k=\bigoplus_{B\in\mathcal B_\gamma}\gl(B)$.
Write $A_m=\C[t_i\mid i\in B_0]$ and $W_m=\Der_{\C}A_m$.
Let $K_m$ be the unital associative subalgebra of $\Kn$
generated by $t_i$ and $\partial_i$ for $i\in B_0$.
If $m=0$, then $A_0=K_0=\C$ and $W_0=0$.
We identify $A_m\otimes\mathfrak k$ with a Lie subalgebra
of $\Wn$ via $f\otimes(t_i\partial_j)\mapsto ft_i\partial_j$
for $f\in A_m$, $B\in\mathcal B_\gamma$ and $i,j\in B$.
We consider weight modules over $K_m$, $W_m$ and $\gl_m$
with respect to $\h\cap\gl_m$, and weight modules over
$\mathfrak k$ with respect to $\h\cap\mathfrak k$.
These definitions depend on $\gamma$, which we omit from the notation
when the context is clear.

We recall the results of
\cite[Theorem~1 and Lemmas~2, 3, 11 and 12]{PS1999} with $\gamma$ chosen as
in \cite[Theorem~2.7]{GS2022}.

\begin{theorem}[{\cite{PS1999,GS2022}}]\label{lem:parabolic-top}
Let $L$ be a simple Harish--Chandra $\Sbar$-module with $\dim L>1$.
There exist $\lambda\in\Supp L$ and a real linear functional
$\gamma:\mathbb R^n\to\mathbb R$ with the following properties.
\begin{enumerate}[label=(\roman*),ref=(\roman*)]
\item
$\gamma(\mu-\lambda)\leq0$ for all $\mu\in\Supp L$.

\item
$L^{\mathrm{top}}$ is a simple $\mathfrak l_{\bar{S}}$-module
with $\mathfrak u_{\bar{S}}L^{\mathrm{top}}=0$.
Moreover, we have
\begin{equation}\label{eq:parabolic-top}
  \Supp L^{\mathrm{top}}
  =\lambda+\Z\Delta(\mathfrak l_{\bar{S}})
  =\lambda+\Z\Delta(\mathfrak l_W),
\end{equation}
and $L$ is the unique simple quotient of
$\Ind_{\mathfrak p_{\bar{S}}}^{\Sbar}L^{\mathrm{top}}$.

\item
\begin{equation}\label{eq:witt-levi}
  \mathfrak l_W=W_m\ltimes(A_m\otimes\mathfrak k).
\end{equation}
\end{enumerate}
\end{theorem}

By an argument similar to those in
\cite[Lemmas~4.2--4.3 and Corollary~4.4]{GS2022},
we obtain the following result.

\begin{lemma}\label{lem:root-string}
Let $L$, $\lambda$ and $\gamma$ be as in
\cref{lem:parabolic-top}.
For every $\mu\in\Supp L^{\mathrm{top}}$, the following assertions hold.
\begin{enumerate}[label=(\roman*),ref=(\roman*)]
\item
For every $i\in B_0$, the map
\begin{align*}
  \partial_i:L^{\mathrm{top}}_\mu
    &\longrightarrow L^{\mathrm{top}}_{\mu-\varepsilon_i},\\
  v &\longmapsto \partial_i v
\end{align*}
is bijective.

\item
For every $B\in\mathcal B_\gamma$ and distinct $a,b\in B$,
the map
\begin{align*}
  t_a\partial_b:L^{\mathrm{top}}_\mu
    &\longrightarrow L^{\mathrm{top}}_{\mu+\varepsilon_a-\varepsilon_b},\\
  v &\longmapsto (t_a\partial_b)v
\end{align*}
is bijective.
\end{enumerate}
\end{lemma}

\begin{proof}
By \cref{lem:parabolic-top}, $L^{\mathrm{top}}$ is a simple
Harish--Chandra $\mathfrak l_{\bar{S}}$-module and
\[
  \Supp L^{\mathrm{top}}
  =\lambda+\Z\Delta(\mathfrak l_{\bar{S}}).
\]

For $i\in B_0$, choose $j\in\{1,\ldots,n\}$ with $j\ne i$
and put
\[
  \alpha=-\varepsilon_i,\qquad
  e=\partial_i,\qquad
  h_\alpha=-2d_i+2d_j,\qquad
  f=-t_i^2\partial_i+2t_i d_j.
\]
For $B\in\mathcal B_\gamma$ and distinct $a,b\in B$, put
\[
  \alpha=\varepsilon_a-\varepsilon_b,\qquad
  e=t_a\partial_b,\qquad
  h_\alpha=d_a-d_b,\qquad
  f=t_b\partial_a.
\]
In both cases, we have $\diver e=\diver h_\alpha=\diver f=0$
and $\gamma(\alpha)=0$.
Hence $e\in(\mathfrak l_{\bar{S}})_\alpha$, $h_\alpha\in\h$
and $f\in(\mathfrak l_{\bar{S}})_{-\alpha}$.
A direct calculation gives
\[
  [h_\alpha,e]=2e,\qquad
  [h_\alpha,f]=-2f,\qquad
  [e,f]=h_\alpha.
\]
Thus $(e,h_\alpha,f)$ is an $\mathfrak{sl}_2$-triple in
$\mathfrak l_{\bar{S}}$. Moreover, both
$\operatorname{ad}\partial_i$ and
$\operatorname{ad}(t_a\partial_b)$ are locally nilpotent on
$\Wn$, and hence on $\mathfrak l_{\bar{S}}$.
Since $\alpha\in\Delta(\mathfrak l_{\bar{S}})$, we have
\[
  \Supp L^{\mathrm{top}}+\Z\alpha
  =\lambda+\Z\Delta(\mathfrak l_{\bar{S}})+\Z\alpha
  =\Supp L^{\mathrm{top}}.
\]

We first show that $e$ acts injectively on $L^{\mathrm{top}}$.
Suppose that $ev=0$ for some $0\ne v\in L^{\mathrm{top}}$.
Since $\operatorname{ad}e$ is locally nilpotent on
$\mathfrak l_{\bar{S}}$, it is also locally nilpotent on
$U(\mathfrak l_{\bar{S}})$.
For $u\in U(\mathfrak l_{\bar{S}})$ and $j\in\Z_{\geq0}$,
we have
\[
  e^j(uv)=\bigl((\operatorname{ad}e)^ju\bigr)v.
\]
Since $L^{\mathrm{top}}=U(\mathfrak l_{\bar{S}})v$ by
simplicity, $e$ acts locally nilpotently on $L^{\mathrm{top}}$.

Fix $\mu\in\Supp L^{\mathrm{top}}$.
Since $\dim L^{\mathrm{top}}_\mu<\infty$, there exists
$d\in\Z_{\geq1}$ such that $e^dL^{\mathrm{top}}_\mu=0$.
Choose $\ell\in\Z_{\geq1}$ such that $\ell\geq d$ and
$\ell>|\mu(h_\alpha)|$.
Since $\Supp L^{\mathrm{top}}+\Z\alpha=\Supp L^{\mathrm{top}}$,
we may choose $0\ne w\in L^{\mathrm{top}}_{\mu+\ell\alpha}$.
By the local nilpotence of $e$, there exists
$r\in\Z_{\geq0}$ such that $e^rw\ne0$ and $e^{r+1}w=0$.
Put $k=\ell+r$ and $v_k=e^rw$.
Then $0\ne v_k\in L^{\mathrm{top}}_{\mu+k\alpha}$,
$ev_k=0$ and $h_\alpha v_k=(\mu(h_\alpha)+2k)v_k$.
Thus we have
\[
  e^kf^kv_k
  =k!\prod_{j=0}^{k-1}
    \bigl(\mu(h_\alpha)+2k-j\bigr)v_k
  \ne0,
\]
where the last inequality follows from
$2k-j\geq k+1>|\mu(h_\alpha)|$ for $0\leq j\leq k-1$.
On the other hand, since $f^kv_k\in L^{\mathrm{top}}_\mu$
and $k\geq d$, we have $e^kf^kv_k=0$,
a contradiction. Hence $e$ acts injectively on $L^{\mathrm{top}}$.

Consider the restricted dual
\[
  (L^{\mathrm{top}})^\vee
  =\bigoplus_{\nu\in\Supp L^{\mathrm{top}}}
    (L^{\mathrm{top}}_\nu)^*
\]
with the $\mathfrak l_{\bar{S}}$-action given by
$(X\varphi)(v)=-\varphi(Xv)$ for $X\in\mathfrak l_{\bar{S}}$,
$\varphi\in(L^{\mathrm{top}})^\vee$ and $v\in L^{\mathrm{top}}$.
We claim that $(L^{\mathrm{top}})^\vee$ is simple over
$\mathfrak l_{\bar{S}}$. Suppose otherwise. Then there exists
a nonzero proper $\mathfrak l_{\bar{S}}$-submodule $N$ of
$(L^{\mathrm{top}})^\vee$.
Put
\[
  N^\perp=\{v\in L^{\mathrm{top}}\mid
  \varphi(v)=0\text{ for all }\varphi\in N\}.
\]
Since $N$ is $\h$-stable and all weight spaces of
$L^{\mathrm{top}}$ are finite-dimensional, we have
$0\subsetneq N^\perp\subsetneq L^{\mathrm{top}}$.
For $X\in\mathfrak l_{\bar{S}}$, $v\in N^\perp$ and
$\varphi\in N$, we have $\varphi(Xv)=-(X\varphi)(v)=0$.
Thus $\mathfrak l_{\bar{S}}N^\perp\subseteq N^\perp$,
contradicting the simplicity of $L^{\mathrm{top}}$.
Hence $(L^{\mathrm{top}})^\vee$ is simple.
Moreover, $\Supp\bigl((L^{\mathrm{top}})^\vee\bigr)
=-\Supp L^{\mathrm{top}}$, and hence
$\Supp\bigl((L^{\mathrm{top}})^\vee\bigr)+\Z\alpha
=\Supp\bigl((L^{\mathrm{top}})^\vee\bigr)$.

Applying the preceding argument to $(L^{\mathrm{top}})^\vee$,
we obtain an injective map
\[
  e:\bigl((L^{\mathrm{top}})^\vee\bigr)_{-\mu-\alpha}
  \longrightarrow
  \bigl((L^{\mathrm{top}})^\vee\bigr)_{-\mu},
\]
that is,
\[
  e:(L^{\mathrm{top}}_{\mu+\alpha})^*
  \longrightarrow (L^{\mathrm{top}}_\mu)^*.
\]
Consequently, $\dim L^{\mathrm{top}}_\mu
\leq\dim L^{\mathrm{top}}_{\mu+\alpha}
=\dim (L^{\mathrm{top}}_{\mu+\alpha})^*
\leq\dim (L^{\mathrm{top}}_\mu)^*
=\dim L^{\mathrm{top}}_\mu$.
Hence $\dim L^{\mathrm{top}}_\mu
=\dim L^{\mathrm{top}}_{\mu+\alpha}$.
It follows that the injective map
$e:L^{\mathrm{top}}_\mu\longrightarrow L^{\mathrm{top}}_{\mu+\alpha}$
is bijective.
Taking $e=\partial_i$ and $e=t_a\partial_b$ gives
(i) and (ii), respectively.
\end{proof}

\begin{proposition}\label{prop:bounded-parabolic-top}
Let $L$, $\lambda$ and $\gamma$ be as in
\cref{lem:parabolic-top}. Then
\[
  \dim L^{\mathrm{top}}_\mu=\dim L_\lambda<\infty
  \qquad(\mu\in\Supp L^{\mathrm{top}}).
\]
In particular, $L^{\mathrm{top}}$ is a bounded
$\mathfrak l_{\bar{S}}$-module. If $m=n$, then $L$ is bounded.
\end{proposition}

\begin{proof}
By \labelcref{eq:parabolic-top,eq:witt-levi}, we have
\[
  \Supp L^{\mathrm{top}}
  =\lambda+\Z\Delta(W_m)+\Z\Delta(\mathfrak k).
\]
Since
\[
  \Z\Delta(W_m)=\sum_{i\in B_0}\Z\varepsilon_i,
  \qquad
  \Z\Delta(\mathfrak k)
  =\sum_{B\in\mathcal B_\gamma}
    \sum_{\substack{a,b\in B\\a\ne b}}
      \Z(\varepsilon_a-\varepsilon_b),
\]
\cref{lem:root-string} gives
$\dim L^{\mathrm{top}}_\mu
=\dim L^{\mathrm{top}}_\lambda
=\dim L_\lambda<\infty$
for every $\mu\in\Supp L^{\mathrm{top}}$.
If $m=n$, then $\gamma=0$ and $L^{\mathrm{top}}=L$.
Hence $L$ is bounded in this case.
\end{proof}

\subsection{Classification of non-bounded modules}
\label{sec:classification-of-the-proper-levi-modules}
\label{sec:the-ambient-witt-tensor}


\begin{proposition}\label{prop:levi-splitting}
  For $m<n$,
put $\mathsf H=\frac{1}{n-m}\sum_{i\notin B_0}d_i$.
Then $\mathsf H\in Z(\mathfrak l_W)$ and the map
\begin{equation}\label{eq:levi-splitting}
  \mathfrak l_W\twoheadrightarrow\mathfrak l_W\cap\Sn,
  \qquad X\longmapsto X-(\diver X)\mathsf H
\end{equation}
is a surjective Lie algebra homomorphism.
\end{proposition}

\begin{proof}
By the definition of $\mathsf H$, we have
$[\mathsf H,W_m]=0$, $\mathsf H(f)=0$ and
$[\mathsf H,t_i\partial_j]=0$ for all $f\in A_m$,
$B\in\mathcal B_\gamma$ and $i,j\in B$.
Hence $[\mathsf H,ft_i\partial_j]
=\mathsf H(f)t_i\partial_j+f[\mathsf H,t_i\partial_j]=0$.
It follows from \labelcref{eq:witt-levi} that
$\mathsf H\in Z(\mathfrak l_W)$.

For $f\in A_m$, $B\in\mathcal B_\gamma$ and $i,j\in B$,
we have $\diver(ft_i\partial_j)=\delta_{i,j}f$.
Hence $\diver X\in A_m$ for every $X\in\mathfrak l_W$ and
$\diver(f\mathsf H)=f$ for every $f\in A_m$.
For every $X\in\mathfrak l_W$, we have
$\diver\bigl(X-(\diver X)\mathsf H\bigr)
=\diver X-\diver X=0$.
Moreover, $X-(\diver X)\mathsf H=X$
for every $X\in\mathfrak l_W\cap\Sn$.
Thus \labelcref{eq:levi-splitting} is well defined and surjective.

For $X\in\mathfrak l_W$ and $f,g\in A_m$, we have
$[X,f\mathsf H]=X(f)\mathsf H$ and $[f\mathsf H,g\mathsf H]=0$.
For $X,Y\in\mathfrak l_W$, \labelcref{eq:divergence-bracket} gives
\begin{align*}
  &[X-(\diver X)\mathsf H,Y-(\diver Y)\mathsf H]\\
  &\quad=[X,Y]-[X,(\diver Y)\mathsf H]
              +[Y,(\diver X)\mathsf H]\\
  &\quad=[X,Y]-\bigl(X(\diver Y)-Y(\diver X)\bigr)\mathsf H\\
  &\quad=[X,Y]-(\diver[X,Y])\mathsf H.
\end{align*}
Thus \labelcref{eq:levi-splitting} is a Lie algebra homomorphism.
\end{proof}

\begin{lemma}\label{lem:parabolic-embedding}
  Assume that $m<n$.
Let $N$ be a simple bounded weight $\mathfrak l_W$-module such that
\[
  \Supp N=\xi+\Z\Delta(\mathfrak l_W),\qquad
  \dim N_\mu=\dim N_\xi\quad(\mu\in\Supp N)
\]
for some $\xi\in\Supp N$. Extend $N$ to a $\mathfrak p_W$-module
by letting $\mathfrak u_WN=0$. Then there is a $\mathfrak p_W$-module
embedding $N\hookrightarrow F(P,V)$ for some simple weight
$\Kn$-module $P$ and some simple weight $\gl_n$-module $V$.
\end{lemma}

\begin{proof}
Suppose first that $m>0$.
By \labelcref{eq:witt-levi}, it follows from \cite[Remark~2.6, Theorem~5.16 and Lemma~6.1]{GS2022} that
there exist a simple weight $\Kn$-module $P$, a simple
weight $\gl_n$-module $V$ and an $\mathfrak l_W$-module
embedding
\[
  \varphi:N\hookrightarrow F(P,V)
\]
such that $\mathfrak u_W\varphi(N)=0$.
Since $\mathfrak u_WN=0$ by definition, $\varphi$ is a
$\mathfrak p_W$-module embedding.

Suppose that $m=0$.
By \cite[Proposition~2.5(a)]{GS2022}, the induced module
$\Ind_{\mathfrak p_W}^{\Wn}N$ has a unique simple
quotient $M$.
By \cite[Section~6.2]{GS2022}, there is a $\Wn$-module
embedding $M\hookrightarrow F(P,V)$ for some simple weight $\Kn$-module $P$ and some simple
weight $\gl_n$-module $V$.
Since $N$ is simple and generates
$\Ind_{\mathfrak p_W}^{\Wn}N$, the canonical surjection
$\Ind_{\mathfrak p_W}^{\Wn}N\twoheadrightarrow M$
restricts to a $\mathfrak p_W$-module embedding
$N\hookrightarrow M$.
Hence there is a $\mathfrak p_W$-module
embedding $N\hookrightarrow F(P,V)$.
\end{proof}

\begin{proposition}\label{prop:nonbounded-tensor-subquotient}
Every simple non-bounded Harish--Chandra $\Sbar$-module is
isomorphic to a simple $\Sbar$-subquotient of $F(P,V)$ for
some simple weight $\Kn$-module $P$ and some simple weight
$\gl_n$-module $V$.
\end{proposition}

\begin{proof}
Let $L$ be a simple non-bounded Harish--Chandra $\Sbar$-module.
Fix $\lambda$ and $\gamma$ as in \cref{lem:parabolic-top}.
By \cref{prop:bounded-parabolic-top}, we have $m<n$.

Since $\mathsf H\in Z(\mathfrak l_{\bar{S}})$,
the $\lambda(\mathsf H)$-eigenspace of $\mathsf H$ in
$L^{\mathrm{top}}$ is an $\mathfrak l_{\bar{S}}$-submodule
containing $L_\lambda$.
By \cref{lem:parabolic-top}(i), $L^{\mathrm{top}}$ is a simple $\mathfrak l_{\bar{S}}$-module, whence
$\mathsf H$ acts on $L^{\mathrm{top}}$ by the scalar
$\lambda(\mathsf H)$.
Thus $\mathsf H$ acts trivially on
$L^{\mathrm{top}}\otimes\C_{-\lambda(\mathsf H)}$.
By \labelcref{eq:levi-splitting}, we define an $\mathfrak l_W$-action
on $L^{\mathrm{top}}\otimes\C_{-\lambda(\mathsf H)}$ by letting
$X\in\mathfrak l_W$ act as $X-(\diver X)\mathsf H$.
For every $X\in\mathfrak l_{\bar{S}}$, we have $\diver X\in\C$.
Since $\mathsf H$ acts trivially on
$L^{\mathrm{top}}\otimes\C_{-\lambda(\mathsf H)}$, we have
\[
  \bigl(X-(\diver X)\mathsf H\bigr)w
  =Xw-(\diver X)\mathsf Hw=Xw
\]
for every $w\in L^{\mathrm{top}}\otimes\C_{-\lambda(\mathsf H)}$.
Thus the $\mathfrak l_W$-action extends the given
$\mathfrak l_{\bar{S}}$-action on $L^{\mathrm{top}}\otimes\C_{-\lambda(\mathsf H)}$.
In particular, $L^{\mathrm{top}}\otimes\C_{-\lambda(\mathsf H)}$ is simple over
$\mathfrak l_W$. Since $\diver d_i=1$ for $1\leq i\leq n$,
\labelcref{eq:parabolic-top} gives
\[
  \Supp(L^{\mathrm{top}}\otimes\C_{-\lambda(\mathsf H)})
  =\bigl(\lambda-\lambda(\mathsf H)\mathbf{1}\bigr)
   +\Z\Delta(\mathfrak l_W).
\]
By \cref{prop:bounded-parabolic-top}, every nonzero weight space
has dimension $\dim L_\lambda<\infty$.

By \cref{lem:parabolic-embedding}, there is a $\mathfrak p_W$-module
embedding
\[
  L^{\mathrm{top}}\otimes\C_{-\lambda(\mathsf H)}
  \hookrightarrow F(P,V).
\]
Since $\mathfrak u_{\bar{S}}\subseteq[\Sbar,\Sbar]=\Sn$,
$\mathfrak u_{\bar{S}}$ acts trivially on $\C_{\lambda(\mathsf H)}$
and $\C_{-\lambda(\mathsf H)}$.
Thus we obtain a $\mathfrak p_{\bar{S}}$-module
embedding
\[
  L^{\mathrm{top}}\hookrightarrow
  F(P,V)\otimes\C_{\lambda(\mathsf H)}
  \cong F\bigl(P,V\otimes\C^{\gl}_{\lambda(\mathsf H)}\bigr).
\]
Denoting the simple weight $\gl_n$-module
$V\otimes\C^{\gl}_{\lambda(\mathsf H)}$ again by $V$, we obtain
a nonzero $\Sbar$-module homomorphism
\[
  \varphi:\Ind_{\mathfrak p_{\bar{S}}}^{\Sbar}L^{\mathrm{top}}
  \longrightarrow F(P,V).
\]
For any $0\ne v\in L^{\mathrm{top}}$, we have
$L^{\mathrm{top}}=U(\mathfrak l_{\bar{S}})v$. Hence
$\im\varphi=U(\Sbar)\varphi( v)\ne0$.
Since $\im\varphi$ is a nonzero cyclic $U(\Sbar)$-module,
it has a maximal proper submodule $N$.
Thus we have the following surjective $\Sbar$-module
homomorphisms
\[
  \Ind_{\mathfrak p_{\bar{S}}}^{\Sbar}L^{\mathrm{top}}
  \twoheadrightarrow\im\varphi
  \twoheadrightarrow\im\varphi/N.
\]
Since $\im\varphi/N$ is simple, \cref{lem:parabolic-top}(i)
gives $\im\varphi/N\cong L$.
Since $N\subsetneq\im\varphi\subseteq F(P,V)$,
$L$ is isomorphic to a simple $\Sbar$-subquotient of $F(P,V)$.
\end{proof}

\begin{theorem}\label{thm:unbounded-classification}
Up to isomorphism, the simple non-bounded
Harish--Chandra $\Sbar$-modules are precisely the modules
\[
  F(\mathsf A_n(\lambda),V),
\]
where $\lambda\in\C^n$ and $V$ is an infinite-dimensional
simple Harish--Chandra $\gl_n$-module such that
$\mathsf A_n(\lambda)$ and $V$ satisfy
\labelcref{eq:finite-multiplicity}.
\end{theorem}

\begin{proof}
Let $L$ be a simple non-bounded Harish--Chandra $\Sbar$-module.
By \cref{prop:nonbounded-tensor-subquotient}, $L$ is isomorphic
to a simple $\Sbar$-subquotient of $F(P,V)$ for some simple
weight $\Kn$-module $P$ and some simple weight $\gl_n$-module $V$.
Choose $\lambda\in\Supp P$. By \labelcref{eq:weyl-factors},
$P\cong\mathsf A_n(\lambda)$.
Since $L$ is non-bounded, $F(P,V)$ is non-bounded.
Hence
\cref{lem:tensor-weight-multiplicities}\labelcref{tensor-weight:boundedness}
gives $\dim V=\infty$.
Since $I_n$ acts on $V$ by a scalar and
$\gl_n=\sln\oplus\C I_n$, the restriction of $V$ to $\sln$
is an infinite-dimensional simple module.
By \cref{prop:simple-tensor-modules}\labelcref{tensor:zero-divergence-simplicity},
$F(P,V)$ is simple over $\Sn$ and hence also over $\Sbar$.
Consequently,
\[
  L\cong F(P,V)\cong F(\mathsf A_n(\lambda),V)
  \qquad\text{as $\Sbar$-modules}.
\]
Fix $0\ne p\in P_\lambda$.
For every $\nu\in\Supp V$, we have
$p\otimes V_\nu\subseteq F(P,V)_{\lambda+\nu}$.
Hence $\dim V_\nu\leq\dim L_{\lambda+\nu}<\infty$.
Thus $V$ is a Harish--Chandra $\gl_n$-module.
By \cref{lem:tensor-weight-multiplicities}\labelcref{tensor-weight:finite-multiplicity},
$\mathsf A_n(\lambda)$ and $V$ satisfy
\labelcref{eq:finite-multiplicity}.

Conversely, let $\lambda$ and $V$ be as in the statement.
Since $\dim V=\infty$, the same argument as above shows that
$F(\mathsf A_n(\lambda),V)$ is simple over $\Sbar$.
By \cref{lem:tensor-weight-multiplicities},
$F(\mathsf A_n(\lambda),V)$ is a non-bounded
Harish--Chandra $\Sbar$-module.
\end{proof}

\vspace*{1em}
\noindent\textbf{Acknowledgement}

R. L\"u is partially supported 
by the National Natural Science Foundation of China (Grant No. 12271383).

\end{document}